\documentclass[final,3p,times]{elsarticle}
\usepackage{nameref}
\usepackage{graphicx}
\usepackage{float}
\usepackage[justification=centering]{caption}
\usepackage{subfigure}
\usepackage{enumitem}
\biboptions{numbers,sort&compress}
\usepackage{amsmath}
\usepackage{amsthm}
\usepackage{amssymb}
\usepackage{enumitem}
\usepackage{flushend}
\usepackage{booktabs}
\usepackage{multirow}
\usepackage{makecell}
\usepackage{picins}
\usepackage{float}
\usepackage{geometry}%µ÷Ò³±ß¾à
\usepackage [colorlinks=true,linkcolor=blue,citecolor=blue,urlcolor=blue,] {hyperref} 
\journal{Stochastic Processes and their Applications}
\UseRawInputEncoding
\begin{document}

\begin{frontmatter}



\title{Almost sure and moment exponential stability of regime-switching diffusions with renewal-driven impulses}

%\tnotetext[1]{This work was supported by the National Natural Science Foundation of China (12601864, 62673226) and the Natural Science Foundation of Shandong Province, China (ZR2026QC0010, ZR2026MS1024).}

\tnotetext[1]{This work was supported by the National Natural Science Foundation of China (12601864, 62333006), the Natural Science Foundation of Shandong Province, China (ZR2026QC0010), and the Guangdong Basic and Applied Basic Research Foundation, China (2024A1515011752).}

%\author[author1,author2]{Xin Liu}
\author[author1]{Xin Liu}
\ead{lxxinliu@163.com}

%\author[author1]{Yuangong Sun}
%\ead{ss\_sunyg@ujn.edu.cn}

\author[author2]{Pei Cheng\corref{cor1}}
%\cormark[1]
%\credit{Data curation, Writing - Original draft preparation}
\ead{chengpei_pi@163.com} 
\cortext[cor1]{Corresponding author.}

\author[author3]{Xinzhi Liu}
\ead{xzliu@uwaterloo.ca}
 
\author[author4]{Feiqi Deng}
\ead{aufqdeng@scut.edu.cn}

\address[author1]{School of Mathematical Sciences, University of Jinan, Jinan, 250022, P.R. China}
\address[author2]{School of Mathematical Sciences, Anhui University, Hefei, 230601, P.R. China}
\address[author3]{Department of Applied Mathematics, University of Waterloo, Waterloo, Ontario, N2L 3G1, Canada}
\address[author4]{Systems Engineering Institute, South China University of Technology, Guangzhou, 510640, P.R. China}

\begin{abstract}
This paper investigates the almost sure and $p$th moment exponential stability of regime-switching diffusions with renewal-driven impulses, where the continuous dynamics and impulsive magnitudes are governed by a common continuous-time Markov chain. We establish the ergodicity of the Markov chain sampled at impulsive instants and obtain a variational characterization of the exponential growth of mode-dependent impulsive
functionals via Markov-renewal large deviation theory. For linear scalar systems, we obtain exact characterizations of the sample and moment Lyapunov exponents, yielding necessary and sufficient conditions for exponential stability. The sample Lyapunov exponent depends on the renewal
distribution only through its mean, whereas the moment Lyapunov exponent generally depends on the entire distribution and is characterized by a matrix-renewal spectral equation. Furthermore, the moment Lyapunov exponent divided by the moment order converges to the sample Lyapunov exponent as the moment order tends to zero. For nonlinear systems, sufficient conditions for both types of exponential stability are established through Lyapunov methods and matrix-renewal analysis. A stochastic Lorenz system illustrates the effects of Brownian noise and the renewal distribution on stability.
\end{abstract}




\end{frontmatter}


\section{Introduction}
\theoremstyle{definition}
\newtheorem{theorem}{Theorem}%[section]
\newtheorem{lemma}{Lemma}%[section]
\newtheorem{definition}{Definition}%[section]
\newtheorem*{prf}{Proof}
\newtheorem{remark}{Remark}%[section]
\newtheorem{corollary}{Corollary}%[section]
\newtheorem{assumption}{Assumption}%[section]
\newtheorem{example}{Example}%[section]

Regime-switching diffusions provide a natural framework for describing stochastic dynamical systems subject to random environmental changes and noise perturbations. Their long-time behavior, including stability, recurrence, and ergodicity, has been extensively investigated
\cite{M1999SPA,MY2006,YZ2010,KZY2007SPA,ZY2007}. In particular, almost sure and moment stability of regime-switching jump diffusions has been studied in \cite{YX2010,ZWYJ2014,CZWW2017}. Another mechanism affecting the long-time behavior of dynamical systems is the occurrence of instantaneous state changes, commonly described by impulsive differential
equations \cite{LBS1989}. Stability results for impulsive stochastic differential equations, including those with Markovian switching,
have been established in \cite{WS2006,TN2022,TY2023,LCC2024SCL}.

While much of the existing literature concerns impulses occurring at prescribed instants, impulsive events may also occur at random times. In this case, their cumulative effects may depend not only on the impulsive magnitudes and average arrival frequency but also on the distribution of interarrival times. Moment exponential stability of stochastic delay systems with random impulses has been investigated in \cite{HZ2019,HZ2020}, and stability results for impulsive stochastic systems with Poisson jumps and regime switching have been obtained in \cite{KXL2025}. More recently, almost sure exponential stability of
nonlinear stochastic systems with renewal-driven impulses has been studied in \cite{HLWY2026}, where the impulsive mappings are governed by an independent discrete-time Markov chain. However, the continuous dynamics in that framework are not modulated by the same switching process, and moment exponential stability has not been addressed.

A further difficulty arises when the continuous dynamics and impulsive magnitudes are governed by a common continuous-time Markov chain, while the impulsive instants are generated by an independent renewal process.
Despite the independence of the switching and renewal processes, the sampled modes and the corresponding interarrival times are generally dependent. Moreover, the continuous and impulsive growth factors are functionals of the same switching trajectory, so their joint expectation cannot, in general, be factorized into the product of their expectations.
These dependencies pose distinct challenges to the characterization of impulsive functionals and moment Lyapunov exponents.

Motivated by these considerations, we investigate the following regime-switching diffusion with renewal-driven impulses:
\begin{equation}\label{eq.system}
	\left\{
	\begin{array}{l}
		\mathrm{d}x(t)
		=
		f(x(t),\alpha(t))\mathrm{d}t
		+
		g(x(t),\alpha(t))\mathrm{d}B(t),
		\quad t\ne\iota_k,\\
		x(t)=\theta(x(t^-),\alpha(t)),
		\quad t=\iota_k,\quad k\in\mathbb N_+,\\
		(x(0),\alpha(0))
		=(x_0,\alpha_0)
		\in\mathbb R^n\times\mathbb M.
	\end{array}
	\right.
\end{equation}
Here $\alpha(t)$ is a continuous-time Markov chain with generator $\Xi$ and finite state space $\mathbb M$, and $B(t)$ is an $m$-dimensional Brownian motion. The coefficients $f:\mathbb R^n\times\mathbb M\rightarrow\mathbb R^n$ and $g:\mathbb R^n\times\mathbb M
\rightarrow\mathbb R^{n\times m}$ are Borel measurable functions, while
$\theta:\mathbb R^n\times\mathbb M\rightarrow\mathbb R^n$
describes the mode-dependent impulsive mapping.
Let $\iota_0=0$ and define
%\begin{equation*}
$N(t)=\max\{k\geq0:\iota_k\leq t\}$,
	$\bar\iota_k=\iota_k-\iota_{k-1}$.
%\end{equation*}
The interarrival times $\{\bar\iota_k\}_{k\geq1}$
are independent and identically distributed (i.i.d.)
positive random variables with common distribution $F$
and finite mean $\mathbb E\bar\iota_k=\lambda$.
The Markov chain, Brownian motion, and renewal process
are assumed to be mutually independent.
The dependence between the sampled modes and renewal
intervals is reflected in the joint transition kernel
\begin{equation*}
	K_{ij}(\mathrm ds)
	=
	\bigl(\mathrm e^{\Xi s}\bigr)_{ij}
	F(\mathrm ds),
	\quad i,j\in\mathbb M.
\end{equation*}
In particular, the conditional distribution of a renewal
interval generally depends on the modes observed at its
endpoints.
This Markov-renewal structure provides a natural framework
for analyzing the cumulative impulsive effects.
The cumulative impulsive contribution is a renewal-reward-type
functional whose rewards depend on the sampled Markov chain.
Large deviation principles for renewal-reward processes
and asymptotic deviation bounds for cumulative processes
have been developed in \cite{Z2023SPA,CCC2023SPA}.
For Markov-renewal processes, a joint large deviation
principle for empirical measures and flows was established
in \cite{MZ2016}.
Together with classical large deviation theory
\cite{DV1975,A1998}, these results allow us to characterize
the exponential growth of mode-dependent impulsive functionals.
The exponential growth rate of the impulsive contribution
alone, however, is insufficient to determine the moment
Lyapunov exponent.
Since the continuous and impulsive growth factors depend
on the same switching trajectory, their joint growth must
be analyzed.
To this end, we construct a weighted matrix-renewal kernel
and use the renewal theorem for quasistochastic matrices
\cite{A2014} to characterize the corresponding exponential
growth rate.
The same approach, combined with Lyapunov comparison
arguments, also yields moment stability criteria for
nonlinear systems.

An important distinction between almost sure and moment
exponential stability concerns their dependence on the
renewal distribution.
For linear scalar systems, the sample Lyapunov exponent
depends on this distribution only through its mean,
whereas the moment Lyapunov exponent generally depends
on the entire distribution.
Nevertheless, the two exponents are related through
the limiting behavior of low-order moments.

The main contributions of this paper are summarized
as follows.
\begin{enumerate}
	\item
	We establish the ergodicity of the Markov chain sampled at random impulsive instants and show that its stationary distribution coincides with that of the original continuous-time Markov chain. By embedding the sampled modes and renewal intervals into a Markov-renewal process, we derive a large deviation principle for the time-normalized
	impulsive arrival measure. This yields a variational characterization of the exponential growth rate of mode-dependent impulsive functionals that accounts for the dependence between the sampled modes and renewal intervals.
	
	\item
	For linear scalar regime-switching diffusions with renewal-driven impulses, we obtain exact characterizations of the sample and $p$th moment Lyapunov exponents under appropriate conditions, yielding necessary and sufficient conditions for both types of exponential stability. While the sample Lyapunov exponent $\Lambda$ is expressed
	in terms of stationary averages, the moment Lyapunov exponent $\Lambda_p$ is characterized by a matrix-renewal spectral equation that incorporates the joint effects of continuous dynamics and random impulses. Furthermore, we establish the consistency relation $\lim_{p\to 0}\Lambda_p/p=\Lambda$, which identifies the sample Lyapunov exponent with the first-order behavior of the moment Lyapunov
	exponent near $p=0$.
	
	\item
	For nonlinear regime-switching diffusions with renewal-driven impulses, we establish sufficient conditions for almost sure and $p$th moment exponential stability using mode-dependent Lyapunov functions,
	exponential martingale inequalities, and matrix-renewal
	comparison methods. The resulting criteria extend the joint switching-renewal analysis to nonlinear systems and account for the
	combined effects of Markovian switching, renewal intervals, mode-dependent impulsive magnitudes, and Brownian perturbations.
	In particular, they reveal the potential stabilizing effect of Brownian noise and the influence of the renewal distribution on moment exponential stability.
\end{enumerate}

The remainder of this paper is organized as follows. Section \ref{sec.Preliminaries} develops the ergodic and large deviation results for the underlying Markov-renewal structure. Section \ref{sec.linear} characterizes the sample and moment Lyapunov exponents of linear scalar systems and establishes their low-order consistency. Section \ref{sec.nonlinear} extends the stability analysis to nonlinear systems.
Section \ref{sec.simulations} illustrates the theoretical
results through a stochastic Lorenz system, with particular
attention to the effects of Brownian noise and the
renewal distribution. Finally, Section \ref{sec.Conclusion} concludes the paper.

{\it Notation:} Let $(\Omega, \mathcal{F},\{\mathcal{F}_{t}\}_{t \geq 0}, \mathbb{P})$ be a complete probability space with a filtration $\{\mathcal{F}_{t}\}_{t \geq 0}$ satisfying the usual conditions. Denote by $\mathbb{E}[\cdot]$ the expectation operator with respect to the probability measure. Let $\mathbb Z$ denote the
set of integers. Let $\mathcal{E}_{n}$ be the $n$-dimensional identity matrix, i.e., a matrix with ones on the main diagonal and zeros elsewhere. Let $|x|$ be the Euclidean norm of vector $x \in \mathbb{R}^{n}$. If set $\mathbb{C}$ is a subset of $\mathbb{D}$, it is denoted by $\mathbb{C}\subset \mathbb{D}$.
For a vector or matrix $A$, its transpose is denoted by $A^{\operatorname{T}}$.
%set $\mathbb{A}$, $\bar{\mathbb{A}}$ denotes the closure of $\mathbb{A}$, ${\mathbb{A}}^o$ the interior of $\mathbb{A}$.
For a matrix $A$, let $|A|=\sqrt{\operatorname{trace}\left(A^{\operatorname{T}} A\right)}$ stands for its trace norm. % and let $\|A\|=\max \{|A x|:|x|=1\}$ be the operator norm. %If $A$ is a symmetric real matrix $\left(A=A^{\operatorname{T}}\right)$, then $\lambda_{\min }(A)$ and $\lambda_{\max }(A)$ are defined as the maximum and minimum eigenvalues of $A$, respectively. 
Let $\mathbf{1}_{\{\omega \in E\}}$ be the indicator function of the event $E$, i.e. it takes $1$ when $ \omega \in E$ and $0$ otherwise. 
For a constant $c$, let $\lfloor c \rfloor $ denote the greatest integer less than or equal to $c$, and $\left\lceil {c} \right\rceil $ denote the smallest integer greater than or equal to $c$.
%For a constant $c$, let $\lfloor c \rfloor $ denote the greatest integer not exceeding $c$. 
Let $B(t)=\left(B_1(t), B_2(t), \cdots, B_m(t)\right)^{\operatorname{T}}$ be an $m$-dimensional $\mathcal{F}_t$-adapted Brownian motion defined on $(\Omega, \mathcal{F},\left\{\mathcal{F}_{t}\right\}_{t \geq 0}, \mathbb{P})$. Let $\alpha=\{\alpha(t):t\geq0\}$
be a right-continuous continuous-time
Markov chain defined on $(\Omega, \mathcal{F},\left\{\mathcal{F}_{t}\right\}_{t \geq 0}, \mathbb{P})$ taking values in a finite state space $\mathbb{M}=\{1,2, \cdots, M\}$ with generator $\Xi=(\xi_{i j})_{M \times M}$ given by
\begin{equation}
	\mathbb{P}\{\alpha(t+\Delta)=j \mid \alpha(t)=i\}=\left\{\begin{aligned}
		\xi_{i j} \Delta+o(\Delta) & \text { if } i \neq j, \\
		1+\xi_{i i} \Delta+o(\Delta) & \text { if } i=j,
	\end{aligned}\right.
\end{equation}
where $\Delta>0$ is sufficiently small, and $\xi_{i j} \geq 0$ is the transition rate from $i$ to $j$ if $i \neq j$ while $\xi_{ii}=-\sum_{j \neq i} \xi_{i j} $. We assume that the Markov chain
$\alpha(t)$, the Brownian motion $B(t)$,
and the renewal counting process $N(t)$
are mutually independent and adapted
to the filtration $\{\mathcal F_t\}_{t\geq0}$.

\section{Preliminaries}
\label{sec.Preliminaries}

\subsection{Definitions and Lemmas}

We first recall the notions of almost sure
and $p$th moment exponential stability.

\begin{definition}\label{de.a.s.}
	\cite{MY2006}
	System \eqref{eq.system} is said to be almost surely exponentially stable if, for every $x_0\neq0$ and
	$\alpha_0\in\mathbb M$,
	\begin{equation*}
		\limsup_{t\to\infty} \frac1t\log|x(t)|<0 \quad\mathrm{a.s.}
	\end{equation*}
\end{definition}

\begin{definition}\label{de.pth.}
	\cite{MY2006}
	For $p>0$, system \eqref{eq.system}
	is said to be $p$th moment
	exponentially stable if,
	for every $x_0\neq0$ and
	$\alpha_0\in\mathbb M$,
	\begin{equation*}
		\limsup_{t\to\infty} \frac1t\log\mathbb E|x(t)|^p<0.
	\end{equation*}
\end{definition}

\subsection{Ergodicity of Markov Chains}

Let $\alpha^\iota(k)=\alpha(\iota_k)$, $k\in\mathbb N$, denote the Markov chain sampled at the random impulsive instants, where $\iota_0=0$.
To establish the ergodicity of
the sampled chain, we impose
the following assumption.

\begin{assumption}\label{A.1}
	The generator $\Xi$ of the continuous-time Markov chain $\alpha(t)$ is irreducible.
\end{assumption}

Under Assumption~\ref{A.1}, the finite-state Markov chain $\alpha(t)$ admits a unique stationary distribution $\varpi=(\varpi_1,\cdots,\varpi_M)$, satisfying $\varpi\Xi=0$ and $
\sum_{i\in\mathbb M}\varpi_i=1$, where $ \varpi_i>0$, $i\in\mathbb M$. 

\begin{theorem}\label{lemma.ergodic}
	Under Assumption~\ref{A.1}, the sampled process $\{\alpha^\iota(k)\}_{k\geq0}$ is a time-homogeneous ergodic
	Markov chain on $\mathbb M$, with one-step transition matrix
	\begin{equation*}
		\bar{\rm P}^\iota = \int_{(0,\infty)} \mathrm e^{\Xi s}F(\mathrm ds) = \mathbb E \left[\mathrm e^{\Xi\bar\iota_1}\right].
	\end{equation*}
	Moreover, its unique stationary distribution coincides with $\varpi$.
\end{theorem}
\begin{proof}
	Since the renewal process is independent of $\alpha(t)$ and the interarrival times are i.i.d., the Markov property of $\alpha(t)$ implies that
	\begin{equation*}
		\begin{aligned}
			&\mathbb P\{\alpha^\iota(k+1)=j\mid\alpha^\iota(0),\cdots,
			\alpha^\iota(k)=i\}=\int_{(0,\infty)}\bigl(\mathrm e^{\Xi s}\bigr)_{ij}F(\mathrm ds).
		\end{aligned}
	\end{equation*}
	Thus $\alpha^\iota(k)$ is a time-homogeneous Markov chain
	with transition matrix
	\begin{equation*}\label{eq.sampled-transition-matrix}
		\bar{\rm P}^\iota=\int_{(0,\infty)}\mathrm e^{\Xi s}F(\mathrm ds).
	\end{equation*}
	Since $\Xi$ is irreducible on the finite state space $\mathbb M$, we have $\bigl(\mathrm e^{\Xi s}\bigr)_{ij}>0$, $s>0$, $ i,j\in\mathbb M$. As $F((0,\infty))=1$, it follows that
	\begin{equation*}
		\bar p^\iota_{ij}=\int_{(0,\infty)}\bigl(\mathrm e^{\Xi s}\bigr)_{ij}F(\mathrm ds)>0.
	\end{equation*}
	Hence $\bar{\rm P}^\iota$ is a strictly positive stochastic matrix.
	Consequently, the sampled chain is irreducible and aperiodic,
	and therefore ergodic. Furthermore, since $\varpi\Xi=0$, we have
	$\varpi\mathrm e^{\Xi s}=\varpi$ for every $s\geq0$. It follows that
	\begin{equation*}
	\varpi\bar{\rm P}^\iota = \int_{(0,\infty)} \varpi\mathrm e^{\Xi s}
	F(\mathrm ds) = \varpi.	
	\end{equation*}
	Thus $\varpi$ is a stationary distribution of the sampled chain.
	Its uniqueness follows from irreducibility.
\end{proof}

Theorem \ref{lemma.ergodic} shows that renewal sampling preserves the
stationary distribution of the original Markov chain. This observation will be used in the almost sure stability analysis. For the exponential growth of impulsive functionals, however, the dependence between the sampled modes and the renewal intervals must also be taken into account.

\subsection{Large deviations for the Markov-renewal coupling}
\label{sec.LDP}

To describe this dependence, we introduce the joint transition kernel
\begin{equation*}\label{eq.MR.kernel}
	\begin{aligned}
		K_{ij}(\mathrm ds) &:= \mathbb P\{\alpha(\iota_k)=j,\,\bar\iota_k\in\mathrm ds\mid \alpha(\iota_{k-1})=i\}=\bigl(\mathrm e^{\Xi s}\bigr)_{ij}
		F(\mathrm ds),\quad i,j\in\mathbb M.
	\end{aligned}
\end{equation*}
Since $\bar p_{ij}^{\iota}>0$ by Theorem~\ref{lemma.ergodic}, define
\begin{equation}\label{eq.psi.ij}
	\psi_{ij}(\mathrm ds) := \frac{ \bigl(\mathrm e^{\Xi s}\bigr)_{ij} }{
		\bar p_{ij}^{\iota} } F(\mathrm ds), \quad i,j\in\mathbb M.
\end{equation}
Then $\psi_{ij}$ is a probability measure on $(0,\infty)$, and
%\begin{equation*}\label{eq.kernel.factorization}
$K_{ij}(\mathrm ds) = \bar p_{ij}^{\iota} \psi_{ij}(\mathrm ds)$.
%\end{equation*}
 To accommodate the dependence of the holding-time distribution on successive sampled modes, introduce the augmented state space $\mathbb E_\iota=\mathbb M^2$ and the pair chain $Z_k= \bigl( \alpha(\iota_k), \alpha(\iota_{k+1}) \bigr)$, $ k\geq0$. 
Its transition probabilities are
\begin{equation}\label{eq.pair.transition}
	\hat p_{(i,j),(u,v)} = \mathbf1_{\{u=j\}} \bar p_{jv}^{\iota},
	\quad (i,j),(u,v)\in\mathbb E_\iota.
\end{equation}
Conditional on $Z_k=(i,j)$, the holding time $\bar\iota_{k+1}$ has distribution $\psi_{ij}$. We next define the empirical measure and flow of the augmented process. Let $[0,\infty]$ denote the one-point compactification of $[0,\infty)$. For bounded continuous functions
$f$ on $\mathbb E_\iota\times[0,\infty]$, define
\begin{equation*}\label{eq.MR.empirical.measure}
	\begin{aligned}
		\mu_t(f) :=   \frac1t \sum_{k=0}^{N(t)-1} \bar\iota_{k+1} f(Z_k,\bar\iota_{k+1})+ \frac{t-\iota_{N(t)}}t f(Z_{N(t)},\bar\iota_{N(t)+1}).
	\end{aligned}
\end{equation*}
The second term accounts for the incomplete terminal renewal interval.
The empirical transition flow is defined by
\begin{equation*}\label{eq.MR.empirical.flow}
	\hat{\mathcal Q}_t(z,z') := \frac1t \sum_{k=0}^{N(t)} \mathbf1_{\{Z_k=z,Z_{k+1}=z'\}}, \quad z,z'\in\mathbb E_\iota.
\end{equation*}
Here the terminal transition is included, consistently with \cite{MZ2016}.

We equip $\mathcal P(\mathbb E_\iota \times[0,\infty])$ with the weak topology and the finite-dimensional nonnegative flow space with its usual topology. For the impulsive dynamics, define
%\begin{equation*}\label{eq.Rt}
	$R_t:= {N(t)}/t$
%\end{equation*}
and on $\{N(t)>0\}$,
\begin{equation*}\label{eq.Vt}
	V_t(j) := \frac1{N(t)} \sum_{k=1}^{N(t)}
	\mathbf1_{\{\alpha(\iota_k)=j\}}, \quad j\in\mathbb M.
\end{equation*}
When $N(t)=0$, let $V_t$ be an arbitrary fixed element of
\begin{equation*}
\mathcal P := \Bigg\{v\in\mathbb R_+^M:\sum_{j=1}^{M}v_j=1\Bigg\}.	 
\end{equation*} 
Define the time-normalized arrival measure by
\begin{equation*}\label{eq.arrival.measure}
	\nu_t(j):=\frac1t\sum_{k=1}^{N(t)}\mathbf1_{\{\alpha(\iota_k)=j\}},
	\quad j\in\mathbb M.
\end{equation*}
Then
%\begin{equation*}\label{eq.nu.RV}
	$|\nu_t|=\sum_{j\in\mathbb M}\nu_t(j)= R_t$
%\end{equation*}
and $\nu_t=R_tV_t$ whenever $R_t>0$.

Our objective is to establish an LDP for $\nu_t$ by contracting the joint empirical measure--flow LDP in \cite{MZ2016}. We first verify that the augmented process satisfies the assumptions of that framework.

\begin{lemma}\label{lem.MR.applicability}

Let Assumption \ref{A.1} hold and suppose that the renewal intervals
$\{\bar\iota_k\}_{k\geq1}$ are i.i.d. positive random variables
with common distribution $F$ and are independent of $\alpha(t)$. Then the augmented process $\{(Z_k,\bar\iota_{k+1})\}_{k\geq0}$ satisfies the assumptions of the finite-state Markov-renewal framework in \cite{MZ2016}.
\end{lemma}
\begin{proof}
	By \eqref{eq.pair.transition}, the augmented chain $\{Z_k\}_{k\geq0}$
	has finite state space $\mathbb E_\iota=\mathbb M^2$ and transition matrix $\hat P$. Since $\bar p^\iota_{ij}>0$ for all $i,j\in\mathbb M$,
	\begin{equation*}
	(\hat P^2)_{(i,j),(u,v)} = \bar p^\iota_{ju} \bar p^\iota_{uv}>0.	 
	\end{equation*} 
	Thus the augmented chain is
	irreducible and aperiodic.
	By \eqref{eq.psi.ij},
	each $\psi_{ij}$ is a probability
	measure on $(0,\infty)$.
	Moreover, for any $n\geq1$,
	$i_0,\cdots,i_n\in\mathbb M$,
	and Borel sets
	$A_1,\cdots,A_n\subset(0,\infty)$,
	the Markov property of $\alpha(t)$
	and the independence of the renewal
	process imply
	\begin{equation*}
		\begin{aligned}
			&\mathbb P\bigl(
			\alpha(\iota_1)=i_1,\cdots,
			\alpha(\iota_n)=i_n,\bar\iota_1\in A_1,\cdots,
			\bar\iota_n\in A_n
			\mid\alpha(\iota_0)=i_0
			\bigr)=
			\prod_{k=1}^{n}
			\bar p^\iota_{i_{k-1}i_k}
			\psi_{i_{k-1}i_k}(A_k).
		\end{aligned}
	\end{equation*}
Conditional on the sampled chain, the holding times are independent, with
\begin{equation*}
\mathbb P\left(\bar\iota_{k+1}\in A\mid (Z_\ell)_{\ell\geq0}\right)=
\psi_{\alpha(\iota_k),\alpha(\iota_{k+1})}(A).	 
\end{equation*} 
Thus, the conditional distribution of $\bar\iota_{k+1}$ depends only
on $Z_k$.
\end{proof}

The preceding lemma verifies the conditions for applying \cite[Theorem 1.1]{MZ2016} to the joint empirical measure and flow of the augmented process. Consequently, their joint law satisfies an LDP with speed $t$ and the good rate function given therein. Note that the empirical flow in
\cite{MZ2016} includes the transition corresponding to the incomplete terminal renewal interval. We retain this convention when applying the
contraction principle below.

\begin{lemma}\label{lem.arrival.LDP}
	Let Assumption \ref{A.1} hold and suppose that the renewal intervals are i.i.d. positive random variables with common distribution $F$ and are independent of $\alpha$. Then the time-normalized arrival measure
\begin{equation*}
	\nu_t(j):=\frac1t\sum_{k=1}^{N(t)}\mathbf1_{\{\alpha(\iota_{k})=j\}},
	\quad j\in\mathbb M, 
\end{equation*} 
	satisfies a large deviation principle on $\mathbb R_+^M$ with speed $t$
	and good rate function
	\begin{equation}\label{eq.arrival.rate}
		\mathcal J(\nu):=\inf\left\{\mathcal I(\mu,Q):
		\mathcal C(\mu,Q)=\nu\right\},
	\end{equation}
	where $\mathcal I_{\mathrm{}}$ is the good rate function in
	\cite[Theorem 1.1]{MZ2016}, and
	\begin{equation*}
	\mathcal C_j(\mu,Q):=\sum_{i\in\mathbb M}\sum_{z'\in\mathbb E_\iota}
	Q((i,j),z'),\quad j\in\mathbb M.	 
	\end{equation*} 
\end{lemma}
\begin{proof}
	By Lemma \ref{lem.MR.applicability}, the augmented process
	$\{(Z_k,\bar\iota_{k+1})\}_{k\geq0}$ satisfies the assumptions of the
	finite-state Markov-renewal model in \cite{MZ2016}.  Hence, by \cite[Theorem 1.1]{MZ2016}, the empirical measure--flow pair
	$(\mu_t,\hat{\mathcal Q}_t)$ satisfies an LDP with speed $t$
	and good rate function $\mathcal I_{\mathrm{}}$ on
	%\begin{equation*}
	$\mathcal X=\mathcal P\bigl(\mathbb E_\iota\times[0,\infty]\bigr)
	\times\mathbb R_+^{\mathbb E_\iota\times\mathbb E_\iota}$,	 
	%\end{equation*} 
	equipped with the weak topology on the first factor and the
	Euclidean topology on the second. Define $\hat\nu_t :=
	\mathcal C(\mu_t,\hat{\mathcal Q}_t)$. Since $\mathbb E_\iota$ is finite, $\mathcal C$ is continuous. Thus, by the contraction principle,
	$\hat\nu_t$ satisfies an LDP with speed $t$ and good rate
	function $\mathcal J$. Moreover, by the definition of $\hat{\mathcal Q}_t$,
	\begin{equation*}
	\begin{aligned}
		\hat\nu_t(j) =\sum_{i\in\mathbb M}\sum_{z'\in\mathbb E_\iota}
		\hat{\mathcal Q}_t((i,j),z') =\frac1t\sum_{k=0}^{N(t)}
		\mathbf1_{\{\alpha(\iota_{k+1})=j\}} =\nu_t(j)+\frac1t
		\mathbf1_{\{\alpha(\iota_{N(t)+1})=j\}}.
	\end{aligned}	 
	\end{equation*} 
	Consequently,
	\begin{equation*}\label{eq.arrival.exponential.equiv}
		\|\hat\nu_t-\nu_t\|_1=\frac1t ,
	\end{equation*}
	where $\|\cdot\|_1$ denotes the $1$-norm on $\mathbb R^M$. For every $\varepsilon>0$, the event
	%\begin{equation*}
	$\left\{ \|\hat\nu_t-\nu_t\|_1 >\varepsilon \right\}$	 
	%\end{equation*} 
	is empty whenever $t>1/\varepsilon$. Therefore,
	\begin{equation*}
	\limsup_{t\to\infty}\frac1t\log\mathbb P\left(\|\hat\nu_t-\nu_t\|_1
    >\varepsilon\right)=-\infty.	 
	\end{equation*} 
	Thus $\hat\nu_t$ and $\nu_t$ are exponentially equivalent
	at speed $t$. By the exponential equivalence principle, $\nu_t$ satisfies the same LDP with good rate function $\mathcal J$.
\end{proof}

For $r>0$ and $v\in\mathcal P$, define $\mathcal I^{\alpha^\iota}(r,v)
:=\mathcal J(rv)$. At $r=0$, set $\mathcal I^{\alpha^\iota}(0,v)
:=\mathcal J(0)$ for all $v\in\mathcal P$. The LDP for $\nu_t$ will be used to characterize the exponential growth of impulsive functionals.
Since the functional involved is generally unbounded, an additional exponential tail estimate is needed to apply the extended Varadhan lemma.
The following lemma provides such an estimate.

\begin{lemma}\label{lem.exponential.N}
	Suppose that the interarrival times $\{\bar\iota_k\}_{k\geq1}$ are i.i.d. positive random variables. Then, for every $c>0$,
	\begin{equation}\label{eq.exponential.N}
		\limsup_{t\to\infty} \frac{1}{t} \log\mathbb{E}\mathrm e^{cN(t)}
		<\infty.
	\end{equation}
	Moreover, for any $c>0$,
	\begin{equation}\label{eq.exponential.tail.N}
		\lim_{L\to\infty} \limsup_{t\to\infty} \frac{1}{t}
		\log\mathbb{E} \left[ \mathrm e^{cN(t)} \mathbf{1}_{\{N(t)>Lt\}}
		\right]  =-\infty.
	\end{equation}
\end{lemma}
\begin{proof}
	Let $S_n:=\sum_{k=1}^{n}\bar\iota_k$, $\phi(\theta):=
	\mathbb{E}\mathrm e^{-\theta\bar\iota_1}$, $\theta>0$. Since $\bar\iota_1>0$ almost surely, the dominated convergence theorem implies $\lim_{\theta\to\infty}\phi(\theta)=0$. For any $c>0$, choose $\theta_c>0$ sufficiently large such that
	%\begin{equation*}\label{eq.phi.condition}
	$\mathrm e^c\phi(\theta_c)<1$.
	%\end{equation*}
	 Since $ \{N(t)\geq n\}=\{S_n\leq t\}$, the exponential Markov inequality gives
	\begin{equation*}\label{eq.N.tail.bound}
		\begin{aligned}
			\mathbb{P}\{N(t)\geq n\} =
			\mathbb{P}\{S_n\leq t\} \leq
			\mathrm e^{\theta_c t}
			\mathbb{E}\mathrm e^{-\theta_c S_n} =
			\mathrm e^{\theta_c t}
			\phi(\theta_c)^n.
		\end{aligned}
	\end{equation*}
	 Consequently,
	\begin{align*}
		\mathbb{E}\mathrm e^{cN(t)} &= \sum_{n=0}^{\infty}
		\mathrm e^{cn}\mathbb{P}\{N(t)=n\} \leq 1+
		\sum_{n=1}^{\infty} \mathrm e^{cn}\mathbb{P}\{N(t)\geq n\} \leq
		1+ \mathrm e^{\theta_c t} \sum_{n=1}^{\infty}
		\left[\mathrm e^c\phi(\theta_c)\right]^n =
		1+\mathrm e^{\theta_c t}
		\frac{\mathrm e^c\phi(\theta_c)}
		{1-\mathrm e^c\phi(\theta_c)}.
	\end{align*}
	 Therefore, there exists a constant $C_c>0$ such that
	\begin{equation*}
	\mathbb{E}\mathrm e^{cN(t)} \leq 1+C_c\mathrm e^{\theta_c t}.	 
	\end{equation*} 
	It follows that
	\begin{equation*}
	\limsup_{t\to\infty} \frac1t\log\mathbb{E}\mathrm e^{cN(t)}
	\leq\theta_c<\infty,	 
	\end{equation*} 
	which proves \eqref{eq.exponential.N}. Next, let $\delta>0$. On the event $\{N(t)>Lt\}$, $\mathrm e^{cN(t)} \leq \mathrm e^{-\delta Lt}
	\mathrm e^{(c+\delta)N(t)}$. Hence,
	\begin{align*}
	 \mathbb{E}
		\left[ \mathrm e^{cN(t)} \mathbf{1}_{\{N(t)>Lt\}}
		\right] \leq \mathrm e^{-\delta Lt} \mathbb{E}\mathrm e^{(c+\delta)N(t)}.
	\end{align*}
	 Applying \eqref{eq.exponential.N} with $c+\delta$ yields
	\begin{align*}
	 \limsup_{t\to\infty} \frac1t \log\mathbb{E} \left[ \mathrm e^{cN(t)}
		\mathbf{1}_{\{N(t)>Lt\}} \right] \leq -\delta L+\theta_{c+\delta}.
	\end{align*}
	 Letting $L\to\infty$, we obtain \eqref{eq.exponential.tail.N}.
	The proof is complete.
\end{proof}

Combining the LDP in Lemma \ref{lem.arrival.LDP} with the exponential tail estimates in Lemma  \ref{lem.exponential.N},
we obtain the following variational characterization.

\begin{theorem}\label{th.MR.LDP}
	Let Assumption~\ref{A.1} hold, and suppose
	that the conditions of
	Lemma \ref{lem.arrival.LDP} are satisfied. 
	Then for any $\beta=(\beta_1,\cdots,\beta_M)^\mathrm T$, $\beta_i>0$, $ i\in\mathbb M$, we have
	\begin{equation}\label{eq.I.beta.definition}
		\begin{aligned}
			\mathfrak I^{\alpha^\iota}(\beta) :=  \lim_{t\to\infty}
			\frac1t\log \mathbb E\exp\left\{\sum_{k=1}^{N(t)}
			\log\beta_{\alpha(\iota_k)}\right\} = 
			\sup_{\nu\in\mathbb R_+^M}\left\{\sum_{j\in\mathbb M}\nu_j\log\beta_j-\mathcal J(\nu)\right\}.
		\end{aligned}
	\end{equation}
	 Equivalently,
	\begin{equation}\label{eq.I.beta.rv}
		\begin{aligned}
			\mathfrak I^{\alpha^\iota}(\beta)=\sup_{r\geq0}\sup_{v\in\mathcal P}
			\left\{r\sum_{j\in\mathbb M}v_j\log\beta_j-\mathcal I^{\alpha^\iota}(r,v)\right\}.
		\end{aligned}
	\end{equation}
\end{theorem}
\begin{proof}
	By the definition of the time-normalized arrival measure $\nu_t$, we obtain
	\begin{equation*}\label{eq.impulse.nu.identity}
		\frac1t\sum_{k=1}^{N(t)}\log\beta_{\alpha(\iota_k)}=\sum_{j\in
			\mathbb M}\nu_t(j)\log\beta_j.
	\end{equation*}
	 Define $\Phi_\beta(\nu):=\sum_{j\in\mathbb M}\nu_j\log\beta_j$, $ \nu\in\mathbb R_+^M$. Then $\Phi_\beta$ is continuous and
	\begin{equation*}
	\exp\left\{\sum_{k=1}^{N(t)}\log\beta_{\alpha(\iota_k)}\right\}
	=\mathrm e^{t\Phi_\beta(\nu_t)}.	 
	\end{equation*} 
	Set $C_\beta:=\max_{j\in\mathbb M}|\log\beta_j|<\infty$. 
	Since
	\begin{equation*}
	|\nu_t|	=\sum_{j\in\mathbb M}\nu_t(j)=\frac{N(t)}t,	 
	\end{equation*} 
	we have
	\begin{equation*}\label{eq.Phi.bound}
		|\Phi_\beta(\nu_t)|	\leq	C_\beta|\nu_t|	=	C_\beta\frac{N(t)}t.
	\end{equation*}
	 We next verify the exponential tail
	condition required by the extended
	Varadhan lemma.
	 For every $L>0$,
	\begin{align*}
		& \mathbb E\left[\mathrm e^{t\Phi_\beta(\nu_t)}\mathbf1_{\{|\nu_t|>L\}}\right] \leq
		\mathbb E\left[\mathrm e^{C_\beta N(t)}
		\mathbf1_{\{N(t)>Lt\}}\right].
	\end{align*}
	 By Lemma \ref{lem.exponential.N},
	\begin{equation}\label{eq.Varadhan.tail}
		\begin{aligned}
			\lim_{L\to\infty}	\limsup_{t\to\infty}
			\frac1t\log\mathbb E\left[\mathrm e^{t\Phi_\beta(\nu_t)}
			\mathbf1_{\{|\nu_t|>L\}}\right]=-\infty.
		\end{aligned}
	\end{equation}
	 Moreover, on every set $K_L:=
	\left\{\nu\in\mathbb R_+^M:|\nu|\leq L\right\}$, the functional $\Phi_\beta$ is continuous and bounded. By Lemma \ref{lem.arrival.LDP},
	$\nu_t$ satisfies a large deviation principle with speed $t$ and good
	rate function $\mathcal J$. Combining this large deviation
	principle with \eqref{eq.Varadhan.tail}, the extended Varadhan lemma yields
	\begin{align*}
		& \lim_{t\to\infty} \frac1t\log \mathbb E \mathrm e^{t\Phi_\beta(\nu_t)} = \sup_{\nu\in\mathbb R_+^M} \left\{
		\Phi_\beta(\nu)-\mathcal J(\nu) \right\}.
	\end{align*}
	 Substituting the definition of $\Phi_\beta$ proves \eqref{eq.I.beta.definition}. Finally, for every $\nu\neq0$,
	write $ r:=|\nu|>0$, $v:=\frac{\nu}{|\nu|}\in\mathcal P$. Then $\nu=rv$ and
	\begin{equation*}
	\Phi_\beta(\nu)=r\sum_{j\in\mathbb M}v_j\log\beta_j.	 
	\end{equation*} 
	By the definition of $\mathcal I^{\alpha^\iota}$,
	$\mathcal J(\nu)=\mathcal I^{\alpha^\iota}(r,v)$. 
	When $\nu=0$, we take $r=0$, and the corresponding rate function
	is independent of $v\in\mathcal P$. Consequently, \eqref{eq.I.beta.definition} is equivalent to \eqref{eq.I.beta.rv}.
	The proof is complete.
\end{proof}

\begin{remark}\label{rem.not.separable}
	The rate function $\mathcal I^{\alpha^\iota}(r,v)$ in
	\eqref{eq.I.beta.rv} is a joint Markov-renewal rate function and, in
	general, cannot be decomposed as
	%\begin{equation*}
	$r\mathcal I^{\alpha^\iota}_1(v) + \mathcal J_N(r)$,	 
	%\end{equation*} 
	where $\mathcal I^{\alpha^\iota}_1$ is the large deviation rate function of the sampled chain and $\mathcal J_N$ is the rate function of the renewal counting process. Indeed, although the renewal process
	is independent of the original continuous-time Markov chain, the
	sampled modes $\alpha(\iota_k)$ and the corresponding renewal intervals $\bar\iota_k$ are coupled through the Markov-renewal kernel
	$K_{ij}(\mathrm ds) = (\mathrm e^{\Xi s})_{ij}F(\mathrm ds)$. 
	Therefore, their large deviations must be treated jointly.
\end{remark}

\section{Linear scalar systems}
\label{sec.linear}

We begin with the linear scalar case, for which the
sample and moment Lyapunov exponents can be characterized
explicitly. Consider the system
\begin{equation}\label{sys.linear}
	\left\{\begin{array}{l} 
		\begin{aligned}
			\mathrm{d}x(t)&=a(\alpha(t))x(t)\mathrm{d}t+b(\alpha(t))x(t)\mathrm{d}\bar B(t),\quad  t\ne  \iota_k , \\
			x(t )&=h(\alpha(t))x(t ^-),\quad  t=\iota_k,\  k\in {\mathbb{N}}_+, 
		\end{aligned}\\
		(x(0),\alpha(0))= (\hat x_0,\hat \alpha_0 )\in\mathbb{R}\times\mathbb{M}.
	\end{array}\right.
\end{equation}
Here $a,b,h:\mathbb M\to\mathbb R$, and $\bar B(t)$ is a one-dimensional
Brownian motion independent of $\alpha(t)$ and the renewal process.
For convenience, write $a_i=a(i)$, $b_i=b(i)$, and $h_i=h(i)$ for $i\in\mathbb M$.

We first establish an explicit representation of the solution.

\begin{theorem}\label{th.exact.solution}
	For any initial value
	$(\hat x_0,\hat\alpha_0)\in\mathbb R\times\mathbb M$,
	system \eqref{sys.linear} admits a unique global solution on
	$[0,\infty)$. Moreover, its exact expression is
	\begin{equation}\label{eq.exact.solution}
		 x(t)=	\hat x_0\exp\left\{\int_0^t
	\left[a(\alpha(s))-\frac{1}{2}b^2(\alpha(s))
			\right]\mathrm ds+\int_0^t b(\alpha(s))\mathrm d\bar B(s)
			\right\}\prod_{k=1}^{N(t)}h(\alpha(\iota_k)),
			\quad t\geq0. 
	\end{equation}
	Here and throughout the paper, an empty product is understood as one,
	that is, $\prod_{k=1}^{0}h(\alpha(\iota_k)):=1$. 
\end{theorem}
\begin{proof}
	For $t\in[0,\iota_1)$, system \eqref{sys.linear} reduces to 
	\begin{equation}\label{eq.linear.noimpulse}
		\mathrm dx(t)=a(\alpha(t))x(t)\mathrm dt+
		b(\alpha(t))x(t)\mathrm d\bar B(t).
	\end{equation}
	Since the coefficients of
	\eqref{eq.linear.noimpulse} are globally Lipschitz continuous and
	satisfy the linear growth condition, a unique global
	strong solution exists.
	 For $\hat x_0\neq0$, applying It\^o's formula, we obtain for $t\in[0,\iota_1)$, 
	\begin{equation*}
	\mathrm d\log|x(t)|=\left[a(\alpha(t))-\frac{1}{2}b^2(\alpha(t))
	\right]\mathrm dt+b(\alpha(t))\mathrm d\bar B(t).
	\end{equation*}
	Consequently,
	\begin{equation}\label{eq.solution.first.interval}
		x(t) =\hat x_0\exp\left\{\int_0^t\left[a(\alpha(s))
		-\frac{1}{2}b^2(\alpha(s))\right]\mathrm ds+\int_0^t
		b(\alpha(s))\mathrm d\bar B(s)\right\}, \quad t\in[0,\iota_1).
	\end{equation}
The same expression also holds when $\hat x_0=0$, since in this case
	$x(t)\equiv0$ on $[0,\iota_1)$.
	 At the impulsive instant $t=\iota_1$, we have
	$x(\iota_1)=h(\alpha(\iota_1))x(\iota_1^-)$. 
	Hence,
	\begin{equation*}
	\begin{aligned}
		x(\iota_1)	= \hat x_0\exp\left\{\int_0^{\iota_1}
		\left[a(\alpha(s))-\frac{1}{2}b^2(\alpha(s))
		\right]\mathrm ds+\int_0^{\iota_1}b(\alpha(s))\mathrm d\bar B(s)
		\right\}  h(\alpha(\iota_1)).
	\end{aligned}
	\end{equation*}
	 Next, for $t\in[\iota_1,\iota_2)$, the system again evolves according
	to \eqref{eq.linear.noimpulse}, which together with \eqref{eq.solution.first.interval}, yields
	\begin{equation*}
	\begin{aligned}
		x(t)&= x(\iota_1)\exp\left\{\int_{\iota_1}^{t}
		\left[a(\alpha(s))-\frac{1}{2}b^2(\alpha(s))\right]\mathrm ds
		+\int_{\iota_1}^{t}b(\alpha(s))\mathrm d\bar B(s)\right\} 
		\\&=  \hat x_0\exp\left\{\int_0^t\left[a(\alpha(s))
		-\frac{1}{2}b^2(\alpha(s))\right]\mathrm ds+\int_0^t
		b(\alpha(s))\mathrm d\bar B(s)\right\}h(\alpha(\iota_1)).
	\end{aligned}
	\end{equation*}
	 Repeating the above argument recursively, for any
	$t\in[\iota_n,\iota_{n+1})$, $n\geq1$, we obtain
	\begin{equation*}
	x(t)=\hat x_0\exp\left\{\int_0^t\left[a(\alpha(s))
	-\frac{1}{2}b^2(\alpha(s))
	\right]\mathrm ds+	\int_0^t
	b(\alpha(s))\mathrm d\bar B(s)\right\}
	\prod_{k=1}^{n}h(\alpha(\iota_k)).
	\end{equation*}
	Since $N(t)=n$ for $t\in[\iota_n,\iota_{n+1})$, \eqref{eq.exact.solution} follows. The strictly positive i.i.d.
	renewal intervals ensure that $\iota_k\to\infty$ almost surely.
	Hence, only finitely many impulses occur on any bounded time interval,
	and the recursive construction gives a unique global solution
	on $[0,\infty)$. This completes the proof.
\end{proof}

%\begin{remark}\label{rem.exact.solution}
%	The exact solution \eqref{eq.exact.solution} separates the three
%	sources governing the long-time behavior of system
%	\eqref{sys.linear}: the continuous drift, the Brownian perturbation,
%	and the random impulsive effect. More precisely,
%	\begin{equation*}
%	\exp\left\{
%	\int_0^t
%	\left[
%	a(\alpha(s))
%	-\frac12 b^2(\alpha(s))
%	\right]\mathrm ds
%	\right\}, 
%	\end{equation*} 
%	describes the continuous deterministic growth along the switching
%	path, $
%	\exp\left\{
%	\int_0^t b(\alpha(s))\mathrm d\bar B(s)
%	\right\}$ 
%	represents the Brownian contribution, whereas
%	$\prod_{k=1}^{N(t)}h(\alpha(\iota_k))$ 
%	contains the joint effect of the renewal process and the Markov chain
%	sampled at the random impulsive instants.
%\end{remark}

The exact solution also gives a complete characterization of the
nonzero property.
\begin{theorem}\label{th.nonzero.linear}
	Let Assumption~\ref{A.1} hold and suppose
	that $\hat x_0\neq0$.
	Then
	\begin{equation}\label{eq.nonzero.condition}
		\mathbb P\{x(t)\neq0\text{ for all }t\geq0\}=1
	\end{equation}
	if and only if $h_i\neq0$, $ i\in\mathbb M$. 
\end{theorem}
\begin{proof}
	Suppose first that $h_i\neq0$ for every $i\in\mathbb M$.
	By \eqref{eq.exact.solution}, the exponential factor is strictly
	positive for every finite $t$ almost surely. Moreover,
$\prod_{k=1}^{N(t)}h(\alpha(\iota_k))\neq0$ 
	for every finite $t$, since $N(t)<\infty$ almost surely and every
	$h_i$ is nonzero. Therefore,
	$x(t)\neq0$, $ t\geq0$, almost surely.
	 Conversely, suppose that $h_{i_0}=0$ for some $i_0\in\mathbb M$.
	Under Assumption \ref{A.1}, Theorem \ref{lemma.ergodic} implies that
	the Markov chain $\{\alpha(\iota_k)\}_{k\geq1}$ is irreducible and
	positive recurrent on the finite state space $\mathbb M$. Hence,
	state $i_0$ is visited almost surely. Let
	\begin{equation*}
	K_{i_0} := \inf\{k\geq1:\alpha(\iota_k)=i_0\}.	 
	\end{equation*} 
	Then $K_{i_0}<\infty$ almost surely, and
	$ x(\iota_{K_{i_0}})=h_{i_0}x(\iota_{K_{i_0}}^-)=0$. 
	Since both the continuous dynamics
	and the impulsive mappings leave
	zero invariant, we have
	$x(t)=0$ for all $t\geq\iota_{K_{i_0}}$,
	contradicting the nonzero property.
\end{proof}

In what follows, we assume $h_i\neq0$ for all $i\in\mathbb M$, so that
solutions starting from nonzero initial states remain nonzero almost surely.

\subsection{Almost sure exponential stability}

We now establish a necessary and sufficient criterion for the almost
sure exponential stability of system \eqref{sys.linear}.

\begin{theorem}\label{th.AS.linear}
	Let Assumption~\ref{A.1} hold and suppose that
	$h_i\neq0$ for all $i\in\mathbb M$. Then, for every
	$\hat x_0\neq0$,
	\begin{equation}\label{eq.sample.exponent}
		\lim_{t\to\infty}
		\frac1t\log|x(t)|=\sum_{i\in\mathbb M}\varpi_i\left(
		a_i-\frac12b_i^2+\frac1\lambda\log|h_i|\right)=:\Lambda
		\quad\text{a.s.}
	\end{equation}
	Consequently, system \eqref{sys.linear} is almost surely
	exponentially stable if and only if $\Lambda <0$.  
\end{theorem}
\begin{proof}
	By Theorem \ref{th.nonzero.linear}, $x(t)\neq0$ a.s. for all
	$t\geq0$. Taking logarithms in \eqref{eq.exact.solution} gives
	\begin{equation}\label{eq.log.solution}
		\begin{aligned}
			\log|x(t)|= &\log|\hat x_0|+\int_0^t\left[a(\alpha(s))
			-\frac12b^2(\alpha(s))\right]\mathrm ds +
			\int_0^t b(\alpha(s))\mathrm d\bar B(s)+\sum_{k=1}^{N(t)}
			\log|h(\alpha(\iota_k))|.
		\end{aligned}
	\end{equation} 
	Let $M(t):=\int_0^t b(\alpha(s))\mathrm d\bar B(s)$. 
	Its quadratic variation satisfies $
	\langle M(t),M(t)\rangle =\int_0^t b^2(\alpha(s))\mathrm ds
	\leq(\max_{i\in\mathbb M}b_i^2 )t$. 
	Therefore, by the strong law of large numbers for continuous local
	martingales,
	\begin{equation}\label{eq.martingale.zero}
		\lim_{t\to\infty}\frac{M(t)}{t}=0\quad\text{a.s.}
	\end{equation}
	 By the ergodic theorem for the finite-state continuous-time Markov
	chain,
	\begin{equation}\label{eq.ctmc.ergodic}
		\begin{aligned}
			&\lim_{t\to\infty}\frac1t\int_0^t
			\left[a(\alpha(s))-\frac12b^2(\alpha(s))
			\right]\mathrm ds =\sum_{i\in\mathbb M}
			\varpi_i\left(a_i-\frac12b_i^2\right)\quad\text{a.s.}
		\end{aligned}
	\end{equation}
	 Furthermore,
	\begin{equation*}
	\frac1t\sum_{k=1}^{N(t)}\log|h(\alpha(\iota_k))|
	=\frac{N(t)}{t}\frac1{N(t)}\sum_{k=1}^{N(t)}
	\log|h(\alpha(\iota_k))|.
	\end{equation*}
	By the renewal strong law \cite{KMT2012},
	\begin{equation*}
	\lim_{t\to\infty}\frac{N(t)}t=\frac1\lambda\quad\text{a.s.},
	\end{equation*}
	and, by Theorem \ref{lemma.ergodic},
	\begin{equation*}
	\lim_{n\to\infty}\frac1n\sum_{k=1}^{n}\log|h(\alpha(\iota_k))|
	=\sum_{i\in\mathbb M}\varpi_i\log|h_i|\quad\text{a.s.}
	\end{equation*}
	Therefore,
	\begin{equation}\label{eq.impulse.ergodic}
		\lim_{t\to\infty}\frac1t\sum_{k=1}^{N(t)}
		\log|h(\alpha(\iota_k))|=\frac1\lambda\sum_{i\in\mathbb M}
		\varpi_i\log|h_i|\quad\text{a.s.}
	\end{equation}
	Dividing \eqref{eq.log.solution} by $t$ and combining
	\eqref{eq.martingale.zero}--\eqref{eq.impulse.ergodic} yields
	\eqref{eq.sample.exponent}. The stability criterion follows directly
	from the definition of almost sure exponential stability.
\end{proof}

\subsection{$p$th moment exponential stability}
\label{subsec.pth}

Theorem~\ref{th.AS.linear} shows that the sample Lyapunov
exponent depends on the renewal distribution only through
its mean.
The situation is different for moment Lyapunov exponents,
since the continuous and impulsive growth factors depend
on the same switching trajectory.
Their joint exponential growth will be analyzed through
a matrix-renewal equation.
For $p>0$, define
\begin{equation}\label{eq.cp.definition}
	c_i(p):=pa_i-\frac{p(1-p)}{2}b_i^2,\quad i\in\mathbb M,
\end{equation}
and let $
	C_p:=\operatorname{diag} (c_1(p),\cdots,c_M(p) )$ and $ 
	D_p := \operatorname{diag} (|h_1|^p,\cdots,|h_M|^p )$. 
We first derive an exact representation of the $p$th moment.

\begin{lemma}\label{lem.pth.representation}
	Suppose that $h_i\neq0$ for all $i\in\mathbb M$. Then, for every
	$p>0$ and $t\geq0$,
	\begin{equation}\label{eq.pth.exact}
		 \begin{aligned}
				\mathbb E|x(t)|^p=|\hat x_0|^p
				\mathbb E\exp\Bigg\{&
				\int_0^t c_{\alpha(s)}(p)\mathrm ds +
				\sum_{k=1}^{N(t)}p\log|h_{\alpha(\iota_k)}|\Bigg\}.
			\end{aligned} 
	\end{equation}
\end{lemma}
\begin{proof}
	By the exact solution \eqref{eq.exact.solution},
	\begin{equation} \label{eq.pth.before.condition}
	\begin{aligned}
		|x(t)|^p= &|\hat x_0|^p\exp\Bigg\{p\int_0^t
		\left[a_{\alpha(s)}-\frac12b_{\alpha(s)}^2\right]\mathrm ds +
		p\int_0^tb_{\alpha(s)}\mathrm d\bar B(s)\Bigg\} 
		\prod_{k=1}^{N(t)}|h_{\alpha(\iota_k)}|^p.
	\end{aligned}	 
	\end{equation}
	 Let 
	 \begin{equation}\label{eq.Gt}
	 \mathcal G_t :=\sigma\{\alpha(s),N(s):0\leq s\leq t\}.
	 \end{equation}
	Since $\bar B(t)$ is independent of both $\alpha(t)$ and the renewal
	process, conditional on $\mathcal G_t$, $
	\int_0^t b_{\alpha(s)}\mathrm d\bar B(s)$ 
	is Gaussian with mean zero and variance
	$\int_0^t b_{\alpha(s)}^2\mathrm ds$. 
	Therefore,
	\begin{equation}\label{eq.Brownian.conditional}
		\mathbb E\left[\left.\exp\left\{p\int_0^t b_{\alpha(s)}\mathrm d\bar B(s)\right\}
		\right|\mathcal G_t
		\right]	=\exp\left\{\frac{p^2}{2}
		\int_0^t b_{\alpha(s)}^2\mathrm ds\right\}.
	\end{equation}
	 Taking conditional expectation in
	\eqref{eq.pth.before.condition} and using
	\eqref{eq.Brownian.conditional}, we obtain
	\begin{align*}
		\mathbb E|x(t)|^p=|\hat x_0|^p\mathbb E\exp\Bigg\{
		 \int_0^t\left[pa_{\alpha(s)}-\frac{p(1-p)}{2}b_{\alpha(s)}^2
		\right]\mathrm ds +\sum_{k=1}^{N(t)}
		p\log|h_{\alpha(\iota_k)}|\Bigg\}.
	\end{align*}
	By \eqref{eq.cp.definition}, this is precisely \eqref{eq.pth.exact}.
\end{proof}

The continuous and impulsive contributions depend on
the same trajectory of $\alpha(t)$, so their expectations
cannot in general be factorized. To characterize their
joint exponential growth, define the matrix-renewal
transform
\begin{equation}\label{eq.matrix-renewal-transform}
	K_p(\gamma)
	:=
	\int_{(0,\infty)}
	\mathrm{e}^{-\gamma s}
	\mathrm{e}^{(\Xi+C_p)s}
	D_p F(\mathrm ds)
\end{equation}
for $\gamma\in\mathbb R$ for which the integral is finite
entrywise.

The following assumption ensures the existence of an
interior spectral root and the applicability of the
Markov-renewal theorem.

\begin{assumption}\label{A.matrix.renewal}
	The interarrival distribution $F$ is nonarithmetic,
	namely, there exists no $d>0$ such that $F(\mathrm d\mathbb Z)=1$.
	For every $p>0$, there exists an open interval
	$\mathcal D_p\subset\mathbb R$ on which $K_p(\gamma)$
	is finite entrywise and a point
	$\Lambda_p\in\mathcal D_p$ satisfying
	\begin{equation}\label{eq.spectral-root}
		\rho(K_p(\Lambda_p))=1.
	\end{equation}
\end{assumption}

Since $K_p(\gamma)$ is strictly positive and strictly
decreasing entrywise in $\gamma$ on its finiteness domain,
the Perron--Frobenius theorem implies that
$\rho(K_p(\gamma))$ is strictly decreasing.
Hence the spectral root $\Lambda_p$ in Assumption \ref{A.matrix.renewal}
is unique.

\begin{theorem}\label{th.pth.exponent}
	Let Assumptions \ref{A.1} and \ref{A.matrix.renewal} hold and suppose that $h_i\ne0$ for all $i\in\mathbb M$.
	Then, for every $p>0$, $\hat{x}_0\ne0$,
	and $i\in\mathbb M$, the solution of system (11)
	satisfies
	\begin{equation}
		\lim_{t\to\infty}
		\frac{1}{t}
		\log\mathbb E_{\hat{x}_0,i}|x(t)|^p
		=\Lambda_p.
	\end{equation}
	Consequently, system \eqref{sys.linear} is $p$th moment
	exponentially stable if and only if $\Lambda_p<0$.
\end{theorem}
\begin{proof}
	For each $i\in\mathbb M$, define
	\begin{equation*}
	U_i(t):=\mathbb E_i\exp\left\{
	\int_0^t c_{\alpha(s)}(p)\mathrm ds+\sum_{k=1}^{N(t)}
	p\log|h_{\alpha(\iota_k)}|\right\}.	 
	\end{equation*} 
	Set $U(t)=(U_1(t),\cdots,U_M(t))^{\mathrm T}$. By conditioning on the first renewal epoch and applying the Feynman--Kac formula,
	we obtain
	\begin{equation}\label{eq.matrix.renewal.equation}
		U(t)=g_p(t)+ \int_{(0,t]}M_p(\mathrm ds)U(t-s),
	\end{equation}
	where $g_p(t)=\bar F(t)\mathrm e^{(\Xi+C_p)t}\boldsymbol{e}$, $\boldsymbol{e}\in\mathbb R^M$
	denote the column vector with
	all entries equal to one, $M_p(\mathrm ds)
=\mathrm e^{(\Xi+C_p)s}D_pF(\mathrm ds)$, and $\bar F(t)=1-F(t)$.
	Conditioning on the number of completed
	renewal intervals also gives
	\begin{equation*}
	U(t)=\sum_{n=0}^{\infty} (M_p^{*n}*g_p)(t),	 
	\end{equation*} 
	where $*$ denotes convolution. For a
	matrix-valued measure $M_p$ and a
	vector-valued function $g_p$, define
	\begin{equation*}
	(M_p*g_p)(t)=\int_{(0,t]}M_p(\mathrm ds)g_p(t-s).	 
	\end{equation*} 
	For two matrix-valued measures $M$ and $Q$,
	their convolution is defined by
	\begin{equation*}
	(M*Q)_{ij}(A)=\sum_{k=1}^{M}\int_{[0,\infty)^2}
	\boldsymbol{e}_{\{s+u\in A\}}M_{ik}(\mathrm ds)Q_{kj}(\mathrm du),	 
	\end{equation*} 
	for every Borel set $A\subseteq[0,\infty)$.
	The convolution powers are defined by
	\begin{equation*}
	M_p^{*0}=I_M\delta_0,\quad M_p^{*n}=M_p*M_p^{*(n-1)},\quad n\geq1,	 
	\end{equation*} 
	where $\delta_0$ is the Dirac measure at zero and
	$(M_p^{*0}*g_p)(t)=g_p(t)$.
	Each term represents the contribution from paths with exactly $n$
	completed renewal intervals before time $t$. Let $\Lambda_p$ be specified by Assumption \ref{A.matrix.renewal} and set $K_p=\mathcal K_p(\Lambda_p)$. Since $K_p$ is strictly positive
	and $\rho(K_p)=1$, there exist positive left and right Perron
	eigenvectors $u_p$ and $v_p$ satisfying
$u_p^{\mathrm T}K_p=u_p^{\mathrm T}$, $K_pv_p=v_p$, and $ u_p^{\mathrm T}v_p=1$. Set $T_p=\operatorname{diag}(v_p)$ and define
	\begin{equation*}
	\hat M_p(\mathrm ds)=T_p^{-1}\mathrm e^{-\Lambda_p s}M_p(\mathrm ds)T_p.	 
	\end{equation*} 
	Then $\hat M_p$ is a Markov-renewal probability kernel
	whose embedded Markov chain has stationary distribution $\hat\pi_{p,i}=u_{p,i}v_{p,i}$. Since $\Lambda_p$ lies in the
	interior of the finiteness domain $\mathcal D_p$, there exists
	$\varepsilon>0$ such that $\mathcal K_p(\Lambda_p-\varepsilon)$
	is finite entrywise. Using
	\begin{equation*}
	s \mathrm e^{-\varepsilon s}\leq\frac1{\mathrm e\varepsilon},
	\quad s\geq0,	 
	\end{equation*} 
	we obtain
\begin{equation*}
\begin{aligned}
	&\int_{(0,\infty)}s \mathrm e^{-\Lambda_p s}M_{p,ij}(\mathrm ds) \leq
	\frac{\mathcal K_{p,ij}	(\Lambda_p-\varepsilon)}
	{\mathrm e\varepsilon}<\infty.
\end{aligned}	 
\end{equation*} 
	Consequently, the stationary
	mean holding time
\begin{equation*}
\hat\mu_p=\sum_{i,j\in\mathbb M}u_{p,i}v_{p,j}\int_{(0,\infty)}
s \mathrm e^{-\Lambda_p s}M_{p,ij}(\mathrm ds)	 
\end{equation*} 
	belongs to $(0,\infty)$. It remains to verify the direct
	Riemann integrability of the transformed forcing term.
	Set $B_p=\Xi+C_p$, $\omega_p=s(B_p)$, and $ d_p=\omega_p-\Lambda_p$. 
	Since $B_p$ is an irreducible
	Metzler matrix, there exists $z_p>0$ such that $B_pz_p=\omega_pz_p$. 
	It follows that
	\begin{equation*}
	\begin{aligned}
		&\mathcal K_p(\Lambda_p-\varepsilon)D_p^{-1}z_p =
		\int_{(0,\infty)}\mathrm e^{-(\Lambda_p-\varepsilon)s}
		\mathrm e^{B_ps}z_pF(\mathrm ds) =z_p\mathbb E
		\mathrm e^{(d_p+\varepsilon)\bar\iota_1}.
	\end{aligned}	 
	\end{equation*} 
	Thus
	\begin{equation*}
	\mathbb E\mathrm e^{(d_p+\varepsilon)\bar\iota_1}
	<\infty.	 
	\end{equation*} 
	By the Perron--Frobenius theorem \cite{HJ2013}, there exists $C_i>0$ such that
	\begin{equation*}
	0\leq\mathrm e^{-\Lambda_p t}g_{p,i}(t)
	\leq C_i \mathrm e^{d_pt}\bar F(t).	 
	\end{equation*} 
	If $d_p<0$, then $\bar F(t)\leq1$ implies
	\begin{equation*}
	\mathrm e^{-\Lambda_p t}g_{p,i}(t)\leq C_i \mathrm e^{d_pt}.	 
	\end{equation*} 
	If $d_p\geq0$, Markov's inequality and the preceding exponential
	moment estimate give
	\begin{equation*}
	\bar F(t) \leq \mathbb E \mathrm e^{(d_p+\varepsilon)\bar\iota_1}
	\mathrm e^{-(d_p+\varepsilon)t},	 
	\end{equation*} 
	and hence $\mathrm e^{-\Lambda_p t}g_{p,i}(t)\leq C_i \mathrm e^{-\varepsilon t}$. 
	Therefore, in either case, there exist constants $C,\delta>0$
	such that
	\begin{equation*}
	0\leq \mathrm e^{-\Lambda_p t}g_{p,i}(t)
	\leq C\mathrm e^{-\delta t}.	 
	\end{equation*} 
	Define $\hat g_p(t)	=\mathrm e^{-\Lambda_p t}T_p^{-1}g_p(t)$. 
	Since $\bar F$ is nonincreasing and $\mathrm e^{(B_p-\Lambda_p I)t}$
	is continuously differentiable, $\hat g_p$ is locally of bounded
	variation. Together with the preceding exponential bound,
	this implies that $\hat g_p$ is componentwise directly
	Riemann integrable. Furthermore, $\hat M_p$ is irreducible and nonarithmetic. Indeed, $\mathrm e^{B_ps}D_p$ is strictly
	positive for every $s>0$, and the conditional holding-time laws of $\hat M_p$ are equivalent to $F$. The positivity of the diagonal
	transitions and the nonarithmeticity of $F$ exclude a nontrivial
	Markov-renewal lattice structure. Now define
	$\hat U(t) = \mathrm e^{-\Lambda_p t}T_p^{-1}U(t)$. 
	Then
	\begin{equation*}
	\hat U(t) = \hat g_p(t) + \int_{(0,t]}
	\hat M_p(\mathrm ds)\hat U(t-s).	 
	\end{equation*} 
	 The kernel $\hat M_p$ is irreducible and nonarithmetic,
	has a finite positive stationary mean holding time, and $\hat g_p$ is componentwise directly Riemann integrable.
	Therefore, the Markov-renewal theorem  \cite[Theorem 1.3]{A2014} yields
	\begin{equation*}
	\lim_{t\to\infty}\hat U(t)=\kappa_p\boldsymbol{e},	 
	\end{equation*} 
	where
	\begin{equation*}
	\kappa_p=\frac1{\hat\mu_p}\sum_{j\in\mathbb M}\hat\pi_{p,j}
	\int_0^\infty\hat g_{p,j}(s) \mathrm ds\in(0,\infty).	 
	\end{equation*} 
	Consequently,
	$U_i(t)=v_{p,i}\mathrm e^{\Lambda_p t}\bigl(\kappa_p+o(1)\bigr)$, 
	which implies
	\begin{equation*}
	\lim_{t\to\infty}\frac1t\log U_i(t)=\Lambda_p.	 
	\end{equation*} 
	Finally, by Lemma \ref{lem.pth.representation},
	\begin{equation*}
	\mathbb E_{\hat x_0,i}|x(t)|^p=|\hat x_0|^pU_i(t).	  
	\end{equation*} 
	Since $\hat x_0\neq0$, we obtain
	\begin{equation*}
	\lim_{t\to\infty}\frac1t\log\mathbb E_{\hat x_0,i}|x(t)|^p
	=\Lambda_p.	 
	\end{equation*} 
	The claimed stability criterion follows.
\end{proof}

\subsection{Consistency relation for Lyapunov exponents}
\label{subsec.consistency}

%Although the sample and moment Lyapunov exponents are characterized by different methods, they are closely related as $p\to0$. To establish this relation, we examine the behavior of the spectral root $\Lambda_p$ near $p=0$. The starting point is the following observation.

In this subsection, we establish the consistency between the sample and low-order moment Lyapunov exponents. Recall that $\Lambda$ and $\Lambda_p$ are defined in heorems \ref{th.AS.linear} and \ref{th.pth.exponent}, respectively. We first record the behavior of the kernel at $p=0$.

\begin{lemma}\label{lem.kernel.zero}
	At $p=0$ and $\gamma=0$,
	\begin{equation*}\label{eq.K00}
		\mathcal K_0(0)=	\int_{(0,\infty)}
		\mathrm e^{\Xi s}F(\mathrm ds)= \bar P^\iota.
	\end{equation*}
	Moreover, $\rho(\mathcal K_0(0))=1$, and $1$ is a simple eigenvalue of $\mathcal K_0(0)$ with right and left eigenvectors $\boldsymbol{e}$ and $\varpi$, respectively, normalized by $\varpi\boldsymbol{e}=1$. 
\end{lemma}
\begin{proof}
	Since $C_0=0$ and $D_0=\mathcal{E}_M$, we have $\mathcal K_0(0)=\bar P^\iota$. By Theorem \ref{lemma.ergodic}, $\bar P^\iota$ is a strictly
	positive stochastic matrix with stationary distribution
	$\varpi$. The assertion follows from the Perron--Frobenius theorem \cite{HJ2013}.
\end{proof}

We can now establish the desired consistency relation.

%\begin{theorem}\label{th.consistency}
%	Let Assumption \ref{A.1} hold and suppose that $h_i\neq0$ for every $i\in\mathbb M$. Assume that there exists an open neighborhood $\mathcal U$ of $(0,0)$ such that
%	\begin{equation*}
%	\mathcal K_p(\gamma)=\int_{(0,\infty)}\mathrm e^{-\gamma s}
%	\mathrm e^{(\Xi+C_p)s}D_pF(\mathrm ds)	 
%	\end{equation*} 
%	is finite entrywise and continuously differentiable with respect to
%	$(p,\gamma)\in\mathcal U$. Suppose further that, for all sufficiently
%	small $p>0$, the spectral root $\Lambda_p$ satisfies the conditions
%	of Theorem \ref{th.pth.exponent}. Then
%	\begin{equation}\label{eq.consistency}
%		\lim_{p\to 0}\frac{\Lambda_p}{p}=\Lambda .%\quad\mathrm{a.s.} 
%	\end{equation}
%	 Equivalently, for every nonzero
%	initial condition,
%	\begin{equation}\label{eq.consistency.full}
%		\lim_{p\to 0}\frac1p\left[\lim_{t\to\infty}
%		\frac1t\log\mathbb E|x(t)|^p\right]=	\lim_{t\to\infty}
%		\frac1t\log|x(t)|
%		\quad\mathrm{a.s.}
%	\end{equation}
%\end{theorem}

\begin{theorem}\label{th.consistency}
	Let Assumption \ref{A.1} hold and suppose that
	$h_i\ne0$ for every $i\in\mathbb M$.
	Assume that $K_p(\gamma)$ is finite entrywise
	and continuously differentiable with respect to
	$(p,\gamma)$ in an open neighborhood of $(0,0)$.
	Suppose further that, for all sufficiently small
	$p>0$, the spectral root $\Lambda_p$ satisfies
	the conditions of Theorem \ref{th.pth.exponent}.
	Then
	\begin{equation}\label{eq.consistency}
		\lim_{p\to0}\frac{\Lambda_p}{p}
		=\Lambda.
	\end{equation}
	Equivalently, for every $\hat x_0\ne0$,
	\begin{equation}\label{eq.consistency.full}
		\lim_{p\to0}
		\frac{1}{p}
		\left[
		\lim_{t\to\infty}
		\frac{1}{t}\log\mathbb E|x(t)|^p
		\right]
		=
		\lim_{t\to\infty}
		\frac{1}{t}\log|x(t)|
		\quad\text{a.s.}
	\end{equation}
\end{theorem}
\begin{proof}
	Let $r(p,\gamma):=\rho (\mathcal K_p(\gamma) )$. 
	By Lemma \ref{lem.kernel.zero}, $r(0,0)=1$. 
	Since the Perron eigenvalue of $\mathcal K_0(0)=\bar P^\iota$ is
	simple, standard perturbation theory for simple eigenvalues gives
	\begin{equation*}\label{eq.r.derivative}
		\frac{\partial r}{\partial\vartheta}(0,0)=\varpi
		\frac{\partial\mathcal K_p(\gamma)}
		{\partial\vartheta}\bigg|_{(p,\gamma)=(0,0)}
		\boldsymbol{e},
		\quad\vartheta\in\{p,\gamma\}.
	\end{equation*}
	 We first calculate the derivative with respect to $\gamma$.
	From the definition of $\mathcal K_p(\gamma)$,
	\begin{equation*}
	\frac{\partial\mathcal K_p(\gamma)}
	{\partial\gamma}\bigg|_{(0,0)}=-
	\int_{(0,\infty)}
	s \mathrm e^{\Xi s}F(\mathrm ds).
	\end{equation*}
	Using $\mathrm e^{\Xi s}\boldsymbol{e}=\boldsymbol{e}$ 
	and $\varpi \mathrm e^{\Xi s}=\varpi$, 
	we obtain
	\begin{equation} \label{eq.r.gamma}
	\begin{aligned}
		\frac{\partial r}{\partial\gamma}(0,0)&=
		-\int_{(0,\infty)}s \varpi \mathrm e^{\Xi s}\boldsymbol{e} F(\mathrm ds) =
		-\int_{(0,\infty)}s F(\mathrm ds) =-\lambda.
	\end{aligned}	 
	\end{equation}
	 Next, we calculate the derivative with respect to $p$. From
	\eqref{eq.cp.definition},
	$c_i'(0)=a_i- b_i^2/2$. Set
	\begin{equation}\label{eq.A0.H}
		A_0:=\operatorname{diag}\left(a_1-\frac12b_1^2,\cdots,a_M-\frac12b_M^2\right)
	\end{equation}
	and
	$ H:=\operatorname{diag}\left(\log|h_1|,\cdots,\log|h_M|\right)$. 
	Then
	$\left.\frac{\mathrm dC_p}{\mathrm dp}\right|_{p=0}=A_0$ and $
	\left.\frac{\mathrm dD_p}{\mathrm dp}\right|_{p=0}=H$. 
	The derivative of the matrix exponential is
	\begin{equation*}\label{eq.matrix.exp.derivative}
		\left.\frac{\partial}{\partial p}\mathrm e^{(\Xi+C_p)s}
		\right|_{p=0}=\int_0^s\mathrm e^{\Xi(s-u)}
		A_0\mathrm e^{\Xi u}\mathrm du.
	\end{equation*}
	Consequently,
	\begin{equation} \label{eq.K.p.derivative}
	\begin{aligned}
		\left.\frac{\partial\mathcal K_p(0)}
		{\partial p}\right|_{p=0}
		=  \int_{(0,\infty)}\left[\int_0^s\mathrm e^{\Xi(s-u)}
		A_0\mathrm e^{\Xi u}\mathrm du\right]F(\mathrm ds) +
		\int_{(0,\infty)}\mathrm e^{\Xi s}H F(\mathrm ds).
	\end{aligned}
	\end{equation} 
	Multiplying \eqref{eq.K.p.derivative} from the left by $\varpi$ and
	from the right by $\boldsymbol{e}$, and using $
	\varpi \mathrm e^{\Xi t}=\varpi$ and $
	\mathrm e^{\Xi t}\boldsymbol{e}=\boldsymbol{e}$, 
	we obtain
	\begin{equation} \label{eq.r.p}
		\begin{aligned}
		\frac{\partial r}{\partial p}(0,0) = & \int_{(0,\infty)} \int_0^s
		\varpi A_0\boldsymbol{e}\mathrm du F(\mathrm ds)
		+\int_{(0,\infty)}
		\varpi H\boldsymbol{e} F(\mathrm ds) \\
		= &\lambda\varpi A_0\boldsymbol{e}+\varpi H\boldsymbol{e}
		 \\= &\lambda\sum_{i\in\mathbb M}\varpi_i
		\left(a_i-\frac12b_i^2\right)+\sum_{i\in\mathbb M}
		\varpi_i\log|h_i|.
	\end{aligned}
\end{equation} 
Since $\Lambda_p$ is determined implicitly by
	$r(p,\Lambda_p)=1$ 
	and $\frac{\partial r}{\partial\gamma}(0,0)=-\lambda\neq0$, 
	the implicit function theorem yields
	$\Lambda_0=0$ 
	and
	\begin{equation}\label{eq.Lambda.derivative}
		\Lambda'_0= -  {\displaystyle\frac{\partial r}{\partial p}(0,0)
		}\bigg/{\displaystyle\frac{\partial r}{\partial\gamma}(0,0)
		}.
	\end{equation}
	Substituting \eqref{eq.r.gamma} and \eqref{eq.r.p} into
	\eqref{eq.Lambda.derivative} gives
	\begin{equation*}\label{eq.Lambda.derivative.final}
	\begin{aligned}
		\Lambda'_0&=\sum_{i\in\mathbb M}
		\varpi_i\left(a_i-\frac12b_i^2\right)+\frac1\lambda
		\sum_{i\in\mathbb M}\varpi_i\log|h_i| =\Lambda.
	\end{aligned}	 
	\end{equation*}
	Since $\Lambda_0=0$,
	\begin{equation*}
	\lim_{p\to 0}\frac{\Lambda_p}{p}=\Lambda'_0=\Lambda.
	\end{equation*}
	This proves \eqref{eq.consistency}. Finally,
	Theorems \ref{th.AS.linear} and \ref{th.pth.exponent} imply
	\eqref{eq.consistency.full}.
\end{proof}

\begin{remark}
	Theorem~\ref{th.consistency} gives
	$\Lambda_p=p\Lambda+o(p)$ as $p\to 0$.
	Thus, although $\Lambda_p$ generally depends on the
	entire renewal distribution, its first-order behavior
	near $p=0$ depends on this distribution only through
	its mean $\lambda$.
\end{remark}

\begin{corollary}\label{cor.small.p}
	Under conditions of Theorem \ref{th.consistency}, if the sample Lyapunov exponent satisfies $\Lambda<0$, 
	then there exists $p_0>0$ such that $\Lambda_p<0$, $0<p<p_0$. 
	Consequently, almost sure exponential stability of system
	\eqref{sys.linear} implies $p$th moment exponential stability for
	all sufficiently small $p>0$.
\end{corollary}
\begin{proof}
	By Theorem \ref{th.consistency},
	$\lim_{p\to 0 } {\Lambda_p}/{p}=\Lambda<0$.
	Hence, there exists $p_0>0$ such that
	$ {\Lambda_p}/{p}<0$ 
	for all $p\in(0,p_0)$. Since $p>0$, it follows that
	$\Lambda_p<0$. The conclusion then follows from
	Theorem \ref{th.pth.exponent}.
\end{proof}

\section{Nonlinear systems}
\label{sec.nonlinear}

We now return to the general nonlinear system
\eqref{eq.system}.
Unlike the linear scalar case, an explicit solution
is generally unavailable.
Nevertheless, suitable Lyapunov functions allow us
to compare its growth with the exponential functionals
studied in the preceding section.
We first establish the existence and nonzero property
of solutions.

%In this section, we investigate the exponential stability of the
%nonlinear stochastic switching system with random impulses
%\begin{equation}\label{sys.nonlinear}
%	\left\{\begin{array}{l} 
%		\begin{aligned}
%			\mathrm{d}x( t )& = f( {x( t ),\alpha( t )} )\mathrm{d}t + g( {x( t ),\alpha( t )} )\mathrm{d}B( t )  ,\quad  t\ne   \iota_k , \\
%			x(t)&=\theta(x(t^-),\alpha(t)),\quad  t=\iota_k,\  k\in {\mathbb{N}}_+,
%		\end{aligned}\\
%		(x(0),\alpha(0))= (x_0,\alpha_0 )\in\mathbb{R}^n\times\mathbb{M},
%	\end{array}\right.
%\end{equation}
%Compared with the linear scalar system considered in
%Section \ref{sec.linear}, an exact solution of
%\eqref{eq.system} is generally unavailable. Therefore, the
%stability analysis will be carried out by means of mode-dependent
%Lyapunov functions. In particular, the $p$th moment stability
%criterion will be obtained by comparing the nonlinear system with
%the matrix-renewal exponential functional developed in the previous
%section.

\subsection{Existence and nonzero property of solutions}

We first impose the standard local Lipschitz condition.

\begin{assumption}\label{A.nonlinear.local}
	For every $R>0$, there exists a constant $L_R>0$ such that
	\begin{equation*}\label{eq.local.Lipschitz}
		|f(x,i)-f(y,i)|+|g(x,i)-g(y,i)|\leq L_R|x-y|
	\end{equation*}
	for all $i\in\mathbb M$ and $x,y\in\mathbb R^n$ satisfying
	$|x|\vee|y|\leq R$. Moreover, $f(0,i)=0$, $ g(0,i)=0$, and $ \theta(0,i)=0$, $i\in\mathbb M$. 
\end{assumption}

Let $C^{2,1}(\mathbb R^n\times\mathbb M;\mathbb R_+)$ denote the
family of nonnegative functions $V(x,i)$ that are twice continuously
differentiable with respect to $x$. For
$V\in C^{2,1}(\mathbb R^n\times\mathbb M;\mathbb R_+)$, define
the operator
\begin{equation*}\label{eq.generator.nonlinear}
	\begin{aligned}
		\mathcal LV(x,i):= &V_x(x,i)f(x,i)+\frac12
		\operatorname{tr}\left[g^\mathrm{T}(x,i)V_{xx}(x,i)
		g(x,i)\right] +\sum_{j\in\mathbb M}\xi_{ij}V(x,j).
	\end{aligned}
\end{equation*}

For each $i\in\mathbb M$, denote by
$\mathcal A_i$ the diffusion generator
corresponding to the fixed mode $i$,
namely,
\begin{equation*}
\mathcal A_iV(x,i)=V_x(x,i)f(x,i)+\frac12\operatorname{tr}
\left[g^\mathrm T(x,i)V_{xx}(x,i)g(x,i)\right].	 
\end{equation*} 
Thus,
\begin{equation*}
\mathcal LV(x,i)=\mathcal A_iV(x,i)+\sum_{j\neq i}\xi_{ij}
[V(x,j)-V(x,i)].	 
\end{equation*} 

The following result guarantees the global existence of the solution.

\begin{theorem}\label{th.nonlinear.existence}
	Let Assumption \ref{A.nonlinear.local} hold.
	Suppose that there exist a function $V\in C^{2,1}
	(\mathbb R^n\times\mathbb M;\mathbb R_+)$ 
	and constants $c_1,c_2>0$ such that
	\begin{equation}\label{eq.existence.radial}
		\lim_{|x|\to\infty}
		\inf_{i\in\mathbb M}V(x,i)=\infty,
	\end{equation}
	\begin{equation}\label{eq.existence.LV}
		\mathcal LV(x,i)\leq c_1(1+V(x,i)),
	\end{equation}
	and
	\begin{equation}\label{eq.existence.impulse}
		V(\theta(x,i),i)\leq c_2(1+V(x,i))
	\end{equation}
	for all $(x,i)\in\mathbb R^n\times\mathbb M$.
	 Then, for every initial condition
	$(x_0,\alpha_0)\in\mathbb R^n\times\mathbb M$,
	system \eqref{eq.system} admits a unique
	global solution on $[0,\infty)$.
\end{theorem}
\begin{proof}
	By Assumption \ref{A.nonlinear.local},
	the corresponding impulse-free system 
	\begin{equation}\label{impulse-free system}
		\left\{\begin{array}{l} 
			\begin{aligned}
				\mathrm{d}y( t )& = f( {y( t ),\alpha( t )} )\mathrm{d}t + g( {y( t ),\alpha( t )} )\mathrm{d}B( t )  ,\quad  t\ge 0,
			\end{aligned}\\
			(y(0),\alpha(0))= (x_0,\alpha_0 )\in\mathbb{R}^n\times\mathbb{M},
		\end{array}\right.
	\end{equation}
	associated with system \eqref{eq.system}
	admits a unique local solution $y(t)$
	up to its explosion time. For $R>|x_0|$, define $\sigma_R
	:= \inf\{t\geq0:|y(t)|\geq R\}$. 
	Applying Dynkin's formula, we obtain
	\begin{equation*}
	\begin{aligned}
	 \mathbb E
		V(y(t\wedge\sigma_R),
		\alpha(t\wedge\sigma_R))  & =
		V(x_0,\alpha_0) + \mathbb E\int_0^{t\wedge\sigma_R}
		\mathcal LV(y(s),\alpha(s)) \mathrm ds\\
		& \leq V(x_0,\alpha_0) + c_1\mathbb E
		\int_0^{t\wedge\sigma_R}
		\bigl(1+V(y(s),\alpha(s))\bigr) \mathrm ds.
	\end{aligned}	 
	\end{equation*} 
	Set $u_R(t)
	:=
	\mathbb E
	V(y(t\wedge\sigma_R),
	\alpha(t\wedge\sigma_R))$. 
	Since $V$ is nonnegative,
	\begin{equation*}
	\begin{aligned}
		u_R(t)&\leq
		V(x_0,\alpha_0)	+c_1\int_0^t	\left[
		1+\mathbb E\left(\mathbf1_{\{s<\sigma_R\}}
		V(y(s),\alpha(s))\right)\right]\mathrm ds\\&\leq
		V(x_0,\alpha_0) +c_1\int_0^t(1+u_R(s))\mathrm ds.
	\end{aligned}	 
	\end{equation*} 
	By Gronwall's inequality,
	\begin{equation*}\label{eq.existence.stopped.bound}
		u_R(t)\leq
		\bigl(V(x_0,\alpha_0)+1\bigr)\mathrm e^{c_1t}-1.
	\end{equation*}
	 Let $m_R := \inf_{\substack{|x|\geq R,\ i\in\mathbb M}}
	V(x,i)$. By \eqref{eq.existence.radial},
	$m_R\to\infty$ as $R\to\infty$. Since $y(t)$ has continuous state paths
	and $|y(\sigma_R)|=R$ on
	$\{\sigma_R\leq t\}$, we have
	\begin{equation*}
	\begin{aligned}
		m_R\mathbb P(\sigma_R\leq t)&\leq\mathbb E
		\left[\mathbf1_{\{\sigma_R\leq t\}}
		V(y(\sigma_R),\alpha(\sigma_R))\right] \leq u_R(t).
	\end{aligned}	 
	\end{equation*} 
Consequently, for every $t\geq0$,
\begin{equation*}
\mathbb P(\sigma_R\leq t) \leq \frac{\bigl(V(x_0,\alpha_0)+1\bigr)
	\mathrm e^{c_1t}-1}{m_R}\longrightarrow0
\quad\text{as }\ R\to\infty.
\end{equation*} 
Thus the impulse-free system \eqref{impulse-free system}
is nonexplosive. We next incorporate the renewal-driven impulses.
	Since the interarrival times $\{\bar\iota_k\}_{k\geq1}$
	are i.i.d. positive random variables with finite mean
	$\lambda>0$, the strong law of large numbers yields
	\begin{equation*}
	\lim_{k\to\infty} \frac{\iota_k}{k} = \lambda>0 \quad\mathrm{a.s.}	 
	\end{equation*} 
	Hence $\iota_k\to\infty$ almost surely, so only finitely
	many impulses occur on each bounded time interval.
	On $[0,\iota_1)$, the solution coincides with that of system \eqref{impulse-free system}. At impulsive time $\iota_1$, the state is updated from $x(\iota_1^-)$ to $x(\iota_1) = \theta(x(\iota_1^-), \alpha(\iota_1))$. Condition \eqref{eq.existence.impulse} ensures that $x(\iota_1)$ is finite almost surely.
	Since the impulse-free system \eqref{impulse-free system} admits a
	unique global strong solution for every finite initial state, the solution can be continued from the $\mathcal F_{\iota_1}$-measurable state $x(\iota_1)$ on $[\iota_1,\iota_2)$. As $\iota_k\to\infty$ almost surely, successive continuation gives a global solution on $[0,\infty)$.
	Pathwise uniqueness follows from that of the impulse-free system
	and the prescribed impulsive mapping, that is, two solutions with the same initial condition and driving processes coincide on each interval
	$[\iota_k,\iota_{k+1})$. This completes the proof.
\end{proof}

For the analysis of almost sure exponential stability, it is useful
to guarantee that a solution starting away from the origin does not
hit the origin in finite time. It follows from \cite[Lemma 5.1]{MY2006} that, under Assumption \ref{A.nonlinear.local}, the state of system \eqref{impulse-free system} remains nonzero, i.e., 
\begin{equation}\label{eq.impulse-free system.nonzero}
	\mathbb P\{y(t)\neq0
	\text{ for all }t\geq0\}=1.
\end{equation}
However, to ensure that the solution of system \eqref{eq.system} also remains nonzero, we impose the following assumption.

\begin{assumption}\label{A.nonlinear.nonzero}
	Assume that for every $i\in\mathbb M$,
	\begin{equation*}\label{eq.theta.nonzero}
		\theta(x,i)\neq0\
		\text{for all }\  x\neq0.
	\end{equation*}
\end{assumption}

\begin{theorem}\label{th.nonlinear.nonzero}
	Let Assumptions \ref{A.nonlinear.local}
	and \ref{A.nonlinear.nonzero} hold.
	Suppose further that system \eqref{eq.system}
	admits a unique global solution.
	If $x_0\neq0$, then
	\begin{equation}\label{eq.nonlinear.nonzero}
		\mathbb P\{x(t)\neq0\text{ for all }t\geq0\}=1.
	\end{equation}
\end{theorem}
\begin{proof}
For $t\in[0,\iota_1)$, Assumption \ref{A.nonlinear.local} and \eqref{eq.impulse-free system.nonzero} yield \eqref{eq.nonlinear.nonzero} holds. Thus
	$x(\iota_1^-)\neq0$ almost surely. In view of Assumption \ref{A.nonlinear.nonzero}, $\theta(x,i)\neq0$ for all $x\neq0$, 
	we have
	\begin{equation*}
	x(\iota_1)=\theta(x(\iota_1^-),\alpha(\iota_1))
	\neq0\quad\text{a.s.}	 
	\end{equation*} 
	Repeating this argument recursively over the impulsive instants gives
	for $ t\geq0$, $x(t)\neq0$ almost surely.
\end{proof}

\subsection{Almost sure exponential stability}

We next establish a sufficient criterion for almost sure exponential
stability. 
As in the linear scalar case, the long-time averages
of the continuous and impulsive contributions can be
treated separately in the almost sure analysis.
Combining these averages with a logarithmic Lyapunov
estimate yields the following stability criterion.

\begin{theorem}\label{th.nonlinear.AS}
	 Let Assumptions \ref{A.1}, \ref{A.nonlinear.local}, and
	\ref{A.nonlinear.nonzero} hold. Suppose that there exist $V\in C^{2,1}
	(\mathbb R^n\times\mathbb M;\mathbb R_+)$, 
	constants $c_1,c_2>0$, $q>0$, and numbers $\gamma_i\in\mathbb R$,
	$\zeta_i\geq0$, and $\beta_i>0$ such that
	\begin{equation}\label{eq.AS.V.bound}
		\begin{aligned}
		\text{(i)}&\ c_1|x|^q\leq V(x,i)\leq c_2|x|^q,\quad 	\text{(ii)}\mathcal LV(x,i)\leq\gamma_iV(x,i), \\ \text{(iii)}&\ |V_x(x,i)g(x,i)|^2\geq\zeta_iV^2(x,i), \quad \text{(iv)}\ V(\theta(x,i),i)
		\leq\beta_iV(x,i).
		\end{aligned}	
	\end{equation}
	for all $x\neq0$ and $i\in\mathbb M$.
	 Then, for every $x_0\neq0$,
	the solution of system
	\eqref{eq.system} satisfies
	\begin{equation}\label{eq.AS.nonlinear.rate}
	 \limsup_{t\to\infty}
			\frac1t\log|x(t)|\leq\frac1q
			\left[\sum_{i\in\mathbb M}
			\varpi_i\left(\gamma_i-\frac12\zeta_i\right)
			+\frac1\lambda\sum_{i\in\mathbb M}\varpi_i\log\beta_i
			\right]\quad\mathrm{a.s.}
	\end{equation}
	 In particular, system
	\eqref{eq.system}
	is almost surely exponentially stable
	provided that
	\begin{equation}\label{eq.AS.nonlinear.condition}
		\sum_{i\in\mathbb M}\varpi_i
		\left(\gamma_i-\frac12\zeta_i\right)+\frac1\lambda
		\sum_{i\in\mathbb M}\varpi_i\log\beta_i<0.
	\end{equation}
\end{theorem}
\begin{proof}
We first establish the existence of a global solution. Since 
	\begin{equation*}
		\lim_{|x|\to\infty}c_1|x|^q=\infty,\quad \mathcal LV(x,i)\leq\left(1+\max_{i\in\mathbb M}|\gamma_i|\right)(1+V(x,i)),\quad V(\theta(x,i),i)\leq\left(\max_{i\in\mathbb M} \beta_i\right) (1+V(x,i)),
	\end{equation*}
	conditions \eqref{eq.existence.radial}--\eqref{eq.existence.impulse} hold, and hence Theorem \ref{th.nonlinear.existence} guarantees the existence and uniqueness of a global solution to system \eqref{eq.system}. If $x_0=0$, then $x(t)\equiv0$, so the assertion \eqref{eq.AS.nonlinear.rate} is immediate. Fix $x_0\neq0$. By the nonzero property \eqref{eq.nonlinear.nonzero}, $x(t)\neq0$
	for all $t\geq0$ almost surely. Set $ W(x,i):=\log V(x,i)$ and $ r_{ij}(x):=\frac{V(x,j)}{V(x,i)}$. Applying the generalized It\^o formula, we have that for $t\in [0,\iota_1)$, 
\begin{equation*}
	\begin{aligned}
		\log V(x(t),\alpha(t))&=\log V(x_0,\alpha_0)+\int_0^t
		\mathcal LW(x(s),\alpha(s))\mathrm ds\\
		&\quad +\int_0^t\frac{V_x(x(s),\alpha(s))g(x(s),\alpha(s))
		}{V(x(s),\alpha(s))
		} \mathrm dB(s)	+\sum_{\substack{i,j\in\mathbb M\\i\neq j}}
		\int_0^t \log\frac{V(x(s^-),j)}{V(x(s^-),i)} \mathrm d\tilde N_{ij}^{\alpha}(s),
	\end{aligned}
\end{equation*}
where $\tilde N_{ij}^{\alpha}(t)
=N_{ij}^{\alpha}(t)- \int_0^t\xi_{ij}
\mathbf1_{\{\alpha(s^-)=i\}} \mathrm ds	$  
and
$N_{ij}^{\alpha}(t)=\sum_{0<s\le t}\mathbf1_{\{
	\alpha(s^-)=i,\,\alpha(s)=j
	\}}$. At the impulsive instant $\iota_1$, (iv) of \eqref{eq.AS.V.bound} gives
	\begin{equation*}
	\log V(x(\iota_1),\alpha(\iota_1))=\log 
		V(\theta(x(\iota_1^-),\alpha(\iota_1))) \leq \log 
		\beta_{\alpha(\iota_1)}+ \log V(x(\iota_1^-),\alpha(\iota_1)).	 
	\end{equation*} 
Hence, for $t\in [\iota_1,\iota_2)$, 
\begin{equation*}
	\begin{aligned}
		\log V(x(t),\alpha(t))
		&=\log V(x(\iota_1),\alpha(\iota_1))
		+\int_{\iota_1}^t\mathcal LW(x(s),\alpha(s))\mathrm ds\\
		&\quad +\int_{\iota_1}^t
		\frac{V_x(x(s),\alpha(s))g(x(s),\alpha(s))}{
			V(x(s),\alpha(s))} \mathrm dB(s)	+\sum_{\substack{i,j\in\mathbb M\\i\neq j}}
		\int_{\iota_1}^t \log\frac{V(x(s^-),j)}{V(x(s^-),i)} \mathrm d\tilde N_{ij}^{\alpha}(s)\\
		&\le \log V(x_0,\alpha_0)+\log 
		\beta_{\alpha(\iota_1)}
		+\int_0^t\mathcal LW(x(s),\alpha(s))\mathrm ds\\
		&\quad +\int_0^t\frac{V_x(x(s),\alpha(s))g(x(s),\alpha(s))
		}{V(x(s),\alpha(s))} \mathrm dB(s)	+\sum_{\substack{i,j\in\mathbb M\\i\neq j}}\int_0^t \log\frac{V(x(s^-),j)}{V(x(s^-),i)} \mathrm d\tilde N_{ij}^{\alpha}(s),
	\end{aligned}
\end{equation*}
By repeating this procedure and using induction, we obtain
\begin{equation}\label{eq.4.3}
	\begin{aligned}
		\log V(x(t),\alpha(t))&\le\log V(x_0,\alpha_0)
		+\int_0^t
		\mathcal LW(x(s),\alpha(s))
		\mathrm ds +M_B(t)+M_\alpha(t)+ \sum_{k=1}^{N(t)}
		\log\beta_{\alpha(\iota_k)}.
	\end{aligned}
\end{equation}
Here
\begin{equation*}
	M_B(t)=\int_0^t\frac{V_x(x(s),\alpha(s))g(x(s),\alpha(s))}{V(x(s),\alpha(s))} \mathrm dB(s)	 \quad\text{and}\quad M_\alpha(t) = \sum_{\substack{i,j\in\mathbb M\\i\neq j}}
	\int_0^t \log\frac{V(x(s^-),j)}{V(x(s^-),i)} \mathrm d\tilde N_{ij}^{\alpha}(s) 
\end{equation*} 
are two local martingales, and the logarithmic generator satisfies
\begin{equation}\label{eq.4.4}
	\begin{aligned}
		\mathcal LW(x,i)= \frac{\mathcal LV(x,i)}{V(x,i)}
		-\frac{|V_x(x,i)g(x,i)|^2} {2V^2(x,i)} +\sum_{j\neq i}\xi_{ij}
		\left(\log r_{ij}(x)-r_{ij}(x)+1\right).
	\end{aligned}	 
\end{equation} 
For any $\epsilon\in (0, 1)$, by the exponential martingale inequality, for any $m\in\mathbb N_+$,
\begin{equation*}
\mathbb P\left\{\sup_{0\leq t\leq m}\left[M_B(t)-\frac{\epsilon}{2} \left\langle M_B(t),M_B(t) \right\rangle_t \right]> \frac{2}{\epsilon}\log m\right\}\le\frac{1}{m^2}.
\end{equation*}
Since $\sum_{m=1}^\infty \frac{1}{m^2}<\infty$, in view of the Borel--Cantelli lemma, for almost all $\omega\in\Omega$, there is an integer $m_0=m_0(\omega)$ such that if $m\ge m_0$, 
\begin{equation}\label{eq.4.5}
M_B(t) \leq \frac{2}{\epsilon}\log m+ \frac{\epsilon}{2} \left\langle M_B(t),M_B(t) \right\rangle_t= \frac{2}{\epsilon}\log m+\frac{\epsilon}{2}\int_{0}^{t}\frac{|V_x(x(s),\alpha(s))g(x(s),\alpha(s))|^2}{V^2(x(s),\alpha(s))}\mathrm{d}s.
\end{equation}
For the Markov-jump martingale, let $h_{ij}(x) = \log\frac{V(x,j)}{V(x,i)}$, $ i\neq j$. For any $\epsilon\in(0,1)$, define
\begin{equation*}
\begin{aligned}
	C_{\alpha,\epsilon}(t) := \int_0^t \sum_{j\neq\alpha(s^-)} \xi_{\alpha(s^-)j} \Big[\mathrm e^{\epsilon h_{\alpha(s^-)j}(x(s^-))}
	-1-\epsilon h_{\alpha(s^-)j}(x(s^-)) \Big]\mathrm ds.
\end{aligned}	 
\end{equation*} 
Then $Z_{\alpha,\epsilon}(t) = \mathrm e^{ \epsilon M_\alpha(t) -C_{\alpha,\epsilon}(t) }$ is a nonnegative local martingale and hence a supermartingale. By the exponential supermartingale inequality (see, e.g., \cite{JS2003}), for every integer $m\in\mathbb N_+$, 
\begin{equation*}
\begin{aligned}
 \mathbb P\Bigg\{ \sup_{0\leq t\leq m} \left[ M_\alpha(t) -\frac1\epsilon C_{\alpha,\epsilon}(t) \right] > \frac2\epsilon\log m \Bigg\} \leq\frac1{m^2}.
\end{aligned}	 
\end{equation*} 
Since $\mathrm e^{\epsilon h} \leq1-\epsilon+\epsilon \mathrm e^h$, $0<\epsilon<1$, we have $C_{\alpha,\epsilon}(t) \leq\epsilon C_\alpha(t)$, 
where
\begin{equation*}
\begin{aligned}
	C_\alpha(t) = \int_0^t \sum_{j\neq\alpha(s^-)} \xi_{\alpha(s^-)j} \left[\mathrm e^{h_{\alpha(s^-)j}(x(s^-))} -1-h_{\alpha(s^-)j}(x(s^-))
	\right]\mathrm ds.
\end{aligned}	 
\end{equation*} 
Consequently,
\begin{equation*}
\mathbb P\Bigg\{ \sup_{0\leq t\leq m} [M_\alpha(t)-C_\alpha(t)] > \frac2\epsilon\log m \Bigg\} \leq\frac1{m^2}.	 
\end{equation*} 
By the Borel--Cantelli lemma, for almost all $\omega\in\Omega$, there is an integer $m_1=m_1(\omega)$ such that if $m\ge m_1$, 
\begin{equation}\label{eq.4.6}
	M_\alpha(t) \leq C_\alpha(t) +\frac2\epsilon\log m.
\end{equation}
Substituting \eqref{eq.4.4}, \eqref{eq.4.5}, and \eqref{eq.4.6} into \eqref{eq.4.3}, and then using (ii) and (iii) of \eqref{eq.AS.V.bound}, we have
\begin{equation*}\label{eq.4.7}
	\begin{aligned}
		\log V(x(t),\alpha(t)) &\le\log V(x_0,\alpha_0) +\int_0^t \left[\gamma_{\alpha(s)}-\frac{1}{2}(1-\epsilon)\zeta_{\alpha(s)}\right] \mathrm ds + \sum_{k=1}^{N(t)}
		\log\beta_{\alpha(\iota_k)}+\frac4\epsilon\log m 
	\end{aligned}
\end{equation*}
for all $0\le t\le m$, $m\ge m_2$, almost surely, where $m_2=m_0\vee m_1$.
Hence, for almost all $\omega\in\Omega$, if $k-1\le t\le k$ and $ m\ge m_2$, by (i) of \eqref{eq.AS.V.bound},
\begin{equation*}
\begin{aligned}
\frac{1}{qt}\log c_1+\frac{1}{t}\log|x(t)| & \le \frac{1}{qt} \left[\log V(x_0,\alpha_0)+\frac4\epsilon\log m \right]\\&\quad+\frac{1}{qt}\int_0^t \left[\gamma_{\alpha(s)}-\frac{1}{2}(1-\epsilon)\zeta_{\alpha(s)}\right] \mathrm ds+\frac{1}{qt}\sum_{k=1}^{N(t)} \log\beta_{\alpha(\iota_k)}.
\end{aligned}
\end{equation*}
Hence, by the ergodic property of Markov chains $\alpha(t)$ and $\alpha_{\iota}(k)$, and the renewal strong law, we have
\begin{equation*}
\limsup_{t\to\infty}\frac{1}{t}\log|x(t)| \le \frac{1}{q}\sum_{i\in\mathbb{M}}\varpi_i\left(\gamma_{i}-\frac{1}{2}(1-\epsilon)\zeta_{i}\right)+\frac{1}{q\lambda}\sum_{i\in\mathbb M}\varpi_i\log\beta_i.
\end{equation*}
Letting $\epsilon\to 0$ yields the assertion \eqref{eq.AS.nonlinear.rate}.
\end{proof}

%\subsection{$p$th moment exponential stability}
%
%
%We next consider the $p$th moment exponential stability. The matrix-renewal approach developed for linear scalar systems can also be used to estimate the moments of nonlinear systems. The idea is to compare the growth of a suitable Lyapunov function with a weighted exponential
%functional that accounts for diffusion, switching, and impulsive effects.

\subsection{$p$th moment exponential stability}

The matrix-renewal approach developed for linear scalar
systems can also be used to estimate the moments of
nonlinear systems. For this purpose, we impose the
following conditions on a mode-dependent Lyapunov function.

\begin{assumption}\label{ass.nonlinear-moment}
	There exist a function
	$V\in C^{2,1}((\mathbb R^n\setminus\{0\})
	\times\mathbb M;\mathbb R_+)$,
	constants $c_1,c_2>0$, $q>0$, and numbers
	$a_i\in\mathbb R$, $0\leq\zeta_i\leq\bar\zeta_i$,
	$\beta_i>0$, and $\chi_{ij}>0$ such that
	\begin{enumerate}
		\item[(i)]
		$c_1|x|^q\leq V(x,i)\leq c_2|x|^q$;
		
		\item[(ii)]
		$\mathcal A_iV(x,i)\leq a_iV(x,i)$;
		
		\item[(iii)]
		$\zeta_iV^2(x,i)
		\leq |V_x(x,i)g(x,i)|^2
		\leq\bar\zeta_iV^2(x,i)$;
		
		\item[(iv)]
		$V(x,j)\leq\chi_{ij}V(x,i)$ for $j\ne i$;
		
		\item[(v)]
		$V(\theta(x,i),i)\leq\beta_iV(x,i)$,
	\end{enumerate}
	for all $x\ne0$ and $i,j\in\mathbb M$.
\end{assumption}

Under Assumption~\ref{ass.nonlinear-moment},
for a given $p>0$, set $r=p/q$ and define
\begin{equation*}
	a_i(p)
	=
	ra_i+\frac{r(r-1)^+}{2}\bar\zeta_i
	-\frac{r(1-r)^+}{2}\zeta_i,
	\quad i\in\mathbb M,
\end{equation*}
where $u^+=\max\{u,0\}$. Let
$A_p=\operatorname{diag}(a_1(p),\cdots,a_M(p))$,
$D_p=\operatorname{diag}(\beta_1^r,\cdots,\beta_M^r)$,
and define the Metzler matrix
$\tilde\Xi_p=(\tilde\xi_{ij}^{(p)})_{M\times M}$ by
\begin{equation*}
	\tilde\xi_{ij}^{(p)}
	=
	\begin{cases}
		\xi_{ij}\chi_{ij}^r, & i\ne j,\\
		\xi_{ii}, & i=j.
	\end{cases}
\end{equation*}
Under Assumption~\ref{A.1}, $\tilde\Xi_p$ is irreducible.

As in the linear scalar case, for $\gamma\in\mathbb R$
such that the following integral is finite entrywise,
define the matrix-renewal transform
\begin{equation}\label{eq.p.Kgamma}
	\mathcal K_p(\gamma)
	=
	\int_{(0,\infty)}
	\mathrm e^{-\gamma s}
	\mathrm e^{(\tilde\Xi_p+A_p)s}
	D_pF(\mathrm ds).
\end{equation}

\begin{theorem}\label{th.nonlinear.pmoment}
	Let Assumptions~\ref{A.1}, \ref{A.nonlinear.local},
	\ref{A.nonlinear.nonzero}, and
	\ref{ass.nonlinear-moment} hold.
	For a given $p>0$, suppose that $F$ is nonarithmetic
	and that $\mathcal K_p(\gamma)$ is finite entrywise
	on an open interval $\mathcal D_p$ containing a point
	$\Lambda_p^V$ satisfying
	\begin{equation}\label{eq.p.spectral.root}
		\rho(\mathcal K_p(\Lambda_p^V))=1.
	\end{equation}
	Then, for every $x_0\ne0$ and $\alpha_0\in\mathbb M$,
	system \eqref{eq.system} admits a unique global
	solution satisfying
	\begin{equation}\label{eq.p.moment.rate}
		\limsup_{t\to\infty}
		\frac1t\log\mathbb E|x(t)|^p
		\leq\Lambda_p^V.
	\end{equation}
	In particular, system \eqref{eq.system} is
	$p$th moment exponentially stable if $\Lambda_p^V<0$.
\end{theorem}

\begin{proof}
	We first establish the existence of a global solution.
	By conditions (i), (ii), (iv), and (v) of
	Assumption~\ref{ass.nonlinear-moment}, we have
	\begin{equation*}
		\lim_{|x|\to\infty}
		\inf_{i\in\mathbb M}V(x,i)=\infty,\quad
		\mathcal LV(x,i)
		\leq
		\left[
		a_i+\sum_{j\ne i}\xi_{ij}(\chi_{ij}-1)
		\right]V(x,i)
		\leq CV(x,i),
	\end{equation*}
	and $V(\theta(x,i),i)\leq\beta_iV(x,i)$,
	where
	$C=\max_{i\in\mathbb M}
		\left|
		a_i+\sum_{j\ne i}\xi_{ij}(\chi_{ij}-1)
		\right|$. 
	For the impulse-free system with initial state
	$y(0)=y_0\ne0$, let
	\begin{equation*}
		\tau_{\varepsilon,R}
		=
		\inf\{t\geq0:|y(t)|\leq\varepsilon
		\text{ or }|y(t)|\geq R\},
	\end{equation*}
	where $0<\varepsilon<|y_0|<R$.
	By It\^o's formula and Gronwall's inequality,
	\begin{equation*}
		\mathbb EV\bigl(y(t\wedge\tau_{\varepsilon,R}),
		\alpha(t\wedge\tau_{\varepsilon,R})\bigr)
		\leq V(y_0,\alpha_0)\mathrm e^{Ct}.
	\end{equation*}
	Consequently,
	\begin{equation*}
		\mathbb P(\tau_R\leq t,\tau_R<\tau_\varepsilon)
		\leq
		\frac{V(y_0,\alpha_0)\mathrm e^{Ct}}{c_1R^q},
	\end{equation*}
	where $\tau_R=\inf\{t\geq0:|y(t)|\geq R\}$ and
	$\tau_\varepsilon=\inf\{t\geq0:|y(t)|\leq\varepsilon\}$.
	By the local Lipschitz condition and the zero-equilibrium
	condition in Assumption~\ref{A.nonlinear.local},
	the impulse-free solution cannot reach the origin
	before its explosion time.
	Letting $\varepsilon\downarrow0$ and then $R\to\infty$
	excludes finite-time explosion.
	As the renewal epochs have no finite accumulation
	point and $\theta$ maps finite states to finite states,
	successive continuation yields a unique global solution
	of \eqref{eq.system}.
	Moreover, Assumption~\ref{A.nonlinear.nonzero}
	ensures that the solution starting from $x_0\ne0$
	remains nonzero almost surely.
	 We next estimate the $p$th moment of the solution.
	By It\^o's formula and conditions (ii)--(iii) of
	Assumption~\ref{ass.nonlinear-moment},
	\begin{equation*}
		\begin{aligned}
			\mathcal A_iV^r(x,i)
			&=
			rV^{r-1}(x,i)\mathcal A_iV(x,i) +
			\frac{r(r-1)}2V^{r-2}(x,i)
			|V_x(x,i)g(x,i)|^2\\
			&\leq a_i(p)V^r(x,i).
		\end{aligned}
	\end{equation*}
	Moreover, conditions (iv) and (v) of
	Assumption~\ref{ass.nonlinear-moment} imply
	\begin{equation*}
		V^r(x,j)\leq\chi_{ij}^rV^r(x,i)
		\quad\text{and}\quad
		V^r(\theta(x,i),i)\leq\beta_i^rV^r(x,i).
	\end{equation*}
	 Fix $t>0$ and condition on $\mathcal G_t$
	defined in \eqref{eq.Gt}.
	Let $\{\sigma_j\}_{j\geq1}$ and
	$\{\iota_k\}_{k\geq1}$ be the switching times
	of $\alpha(t)$ and the impulsive times, respectively.
	These two sequences are almost surely disjoint
	by independence.
	Arranging their times in $(0,t]$ in increasing order
	and adding $t$ if necessary, we obtain
	\begin{equation*}
		0=T_0<T_1<\cdots<T_J=t.
	\end{equation*}
	For $\ell=1,\cdots,J$, let $i_{\ell-1}$ denote
	the constant mode on $(T_{\ell-1},T_\ell)$
	and let $i_\ell=\alpha(T_\ell)$.
	Define
	\begin{equation*}
		\kappa_\ell=
		\begin{cases}
			\chi_{i_{\ell-1}i_\ell}^r,
			&\text{if }T_\ell
			\text{ is a switching instant},\\
			\beta_{i_{\ell-1}}^r,
			&\text{if }T_\ell
			\text{ is an impulsive instant},\\
			1,
			&\text{otherwise}.
		\end{cases}
	\end{equation*}
	At an impulsive instant, $i_\ell=i_{\ell-1}$.
	 Conditional on $\mathcal G_t$, the switching and
	impulsive instants are fixed, and $B$ remains a
	Brownian motion with respect to its own filtration.
	On each fixed-mode interval, the generator inequality
	for $V^r$ implies that
	\begin{equation*}
		\mathrm e^{-a_{i_{\ell-1}}(p)(s-T_{\ell-1})}
		V^r(x(s),i_{\ell-1}),
		\quad T_{\ell-1}\leq s<T_\ell,
	\end{equation*}
	is a nonnegative local supermartingale under the
	conditional law.
	By localization and Fatou's lemma, we obtain
	\begin{equation*}
		\begin{aligned}
			&\mathbb E\left[
			V^r(x(T_\ell^-),i_{\ell-1})
			\mid\mathcal G_t\vee
			\mathcal F_{T_{\ell-1}}
			\right] \leq
			\mathrm e^{a_{i_{\ell-1}}(p)
				(T_\ell-T_{\ell-1})}
			V^r(x(T_{\ell-1}),i_{\ell-1}).
		\end{aligned}
	\end{equation*}
	At $T_\ell$, the switching and impulsive
	comparison conditions give
	\begin{equation*}
		V^r(x(T_\ell),i_\ell)
		\leq
		\kappa_\ell V^r(x(T_\ell^-),i_{\ell-1}).
	\end{equation*}
	Since $\kappa_\ell$ is $\mathcal G_t$-measurable,
	taking conditional expectations and using the tower
	property yield
	\begin{equation}\label{eq.p.recursive}
		\begin{aligned}
			&\mathbb E\left[
			V^r(x(T_\ell),\alpha(T_\ell))
			\mid\mathcal G_t
			\right]\\
			&\quad\leq
			\kappa_\ell
			\mathbb E\left[
			V^r(x(T_\ell^-),i_{\ell-1})
			\mid\mathcal G_t
			\right]\\
			&\quad\leq
			\kappa_\ell
			\mathrm e^{a_{i_{\ell-1}}(p)
				(T_\ell-T_{\ell-1})}
			\mathbb E\left[
			V^r(x(T_{\ell-1}),\alpha(T_{\ell-1}))
			\mid\mathcal G_t
			\right].
		\end{aligned}
	\end{equation}
	Iterating \eqref{eq.p.recursive}, we obtain
	\begin{equation*}
		\begin{aligned}
			&\mathbb E\left[
			V^r(x(T_J),\alpha(T_J))
			\mid\mathcal G_t
			\right] \leq
			V^r(x_0,\alpha_0)
			\exp\left\{
			\sum_{\ell=1}^{J}
			a_{i_{\ell-1}}(p)(T_\ell-T_{\ell-1})
			\right\}
			\prod_{\ell=1}^{J}\kappa_\ell.
		\end{aligned}
	\end{equation*}
	Since the mode is constant between successive
	event times,
	\begin{equation*}
		\sum_{\ell=1}^{J}
		a_{i_{\ell-1}}(p)(T_\ell-T_{\ell-1})
		=
		\int_0^t a_{\alpha(s)}(p)\,\mathrm ds,
	\end{equation*}
	and
	\begin{equation*}
		\prod_{\ell=1}^{J}\kappa_\ell
		=
		\prod_{\substack{0<s\leq t\\
				\alpha(s^-)\ne\alpha(s)}}
		\chi_{\alpha(s^-),\alpha(s)}^r
		\prod_{k=1}^{N(t)}
		\beta_{\alpha(\iota_k)}^r.
	\end{equation*}
	Taking expectations gives
	\begin{equation}\label{eq.p.unconditional.comparison}
		\begin{aligned}
			&\mathbb EV^r(x(t),\alpha(t))  \leq
			V^r(x_0,\alpha_0)
			\mathbb E_{\alpha_0}\Bigg[
			\mathrm e^{\int_0^t
				a_{\alpha(s)}(p)\,\mathrm ds}
			\prod_{\substack{0<s\leq t\\
					\alpha(s^-)\ne\alpha(s)}}
			\chi_{\alpha(s^-),\alpha(s)}^r
			\prod_{k=1}^{N(t)}
			\beta_{\alpha(\iota_k)}^r
			\Bigg].
		\end{aligned}
	\end{equation}
	 It remains to determine the exponential growth rate
	of the expectation on the right-hand side of
	\eqref{eq.p.unconditional.comparison}.
	Denote this expectation by $U_{\alpha_0}(t)$
	and set $U(t)=(U_i(t))_{i\in\mathbb M}$.
	By the weighted Feynman--Kac formula and conditioning
	on the first renewal interval, we obtain
	\begin{equation*}
		U(t)=g_p(t)+
		\int_{(0,t]}M_p(\mathrm ds)U(t-s),
	\end{equation*}
	where
	$g_p(t)=\bar F(t)\mathrm e^{B_pt}\mathbf1$,
	$M_p(\mathrm ds)=\mathrm e^{B_ps}D_pF(\mathrm ds)$,
	and $B_p=\tilde\Xi_p+A_p$.
	Since $B_p$ is an irreducible Metzler matrix and
	$D_p$ is a positive diagonal matrix, this renewal
	equation has the same form as
	\eqref{eq.matrix.renewal.equation}.
	By the nonarithmeticity of $F$ and
	\eqref{eq.p.Kgamma}--\eqref{eq.p.spectral.root},
	the associated harmonic transform yields an
	irreducible nonarithmetic Markov-renewal kernel
	with finite positive mean holding time.
	The transformed forcing term is componentwise
	directly Riemann integrable, as in the proof of
	Theorem~\ref{th.pth.exponent}.
	The same matrix-renewal argument therefore gives
	\begin{equation*}
		\lim_{t\to\infty}
		\frac1t\log U_i(t)=\Lambda_p^V,
		\quad i\in\mathbb M.
	\end{equation*}
	 Finally, condition (i) of
	Assumption~\ref{ass.nonlinear-moment} gives
	$c_1^r|x|^p\leq V^r(x,i)\leq c_2^r|x|^p$.
	Hence, by \eqref{eq.p.unconditional.comparison},
	\begin{equation*}
		\mathbb E|x(t)|^p
		\leq
		\left(\frac{c_2}{c_1}\right)^r
		|x_0|^pU_{\alpha_0}(t).
	\end{equation*}
	This proves \eqref{eq.p.moment.rate}.
	If $\Lambda_p^V<0$, then for every
	$\delta\in(0,-\Lambda_p^V)$,
	the matrix-renewal asymptotics imply that there
	exists a constant $C_\delta>0$, independent of
	the initial state, such that
	\begin{equation*}
		\mathbb E|x(t)|^p
		\leq C_\delta|x_0|^p\mathrm e^{-\delta t},
		\quad t\geq0.
	\end{equation*}
	Hence, system \eqref{eq.system} is
	$p$th moment exponentially stable.
\end{proof}
 For a mode-independent Lyapunov function $V$ with $q=1$,
we may take $\chi_{ij}=1$ for all $i\ne j$, so that
$\tilde\Xi_p=\Xi$. In this case,
\begin{equation*}
	a_i(p)
	=
	pa_i+\frac{p(p-1)^+}{2}\bar\zeta_i
	-\frac{p(1-p)^+}{2}\zeta_i,
	\quad i\in\mathbb M,
\end{equation*}
and the matrix-renewal transform \eqref{eq.p.Kgamma}
reduces to
\begin{equation}\label{eq.p.mode.independent.Kgamma}
	\mathcal K_p(\gamma)
	=
	\int_{(0,\infty)}
	\mathrm e^{-\gamma s}
	\mathrm e^{(\Xi+A_p)s}
	D_pF(\mathrm ds),
\end{equation}
where
$A_p=\operatorname{diag}(a_1(p),\cdots,a_M(p))$
and
$D_p=\operatorname{diag}(\beta_1^p,\cdots,\beta_M^p)$.

\begin{corollary}\label{cor.nonlinear.mode.independent}
	Let Assumptions~\ref{A.1}, \ref{A.nonlinear.local},
	and \ref{A.nonlinear.nonzero} hold.
	Suppose that Assumption~\ref{ass.nonlinear-moment}
	holds with a mode-independent Lyapunov function
	$V$ and $q=1$.
	For a given $p>0$, assume that $F$ is nonarithmetic
	and that the transform
	\eqref{eq.p.mode.independent.Kgamma}
	satisfies the finiteness and interior spectral-root
	conditions of Theorem~\ref{th.nonlinear.pmoment}.
	Then, for every $x_0\ne0$,
	\begin{equation*}
		\limsup_{t\to\infty}
		\frac1t\log\mathbb E|x(t)|^p
		\leq\Lambda_p^V.
	\end{equation*}
	In particular, system \eqref{eq.system} is
	$p$th moment exponentially stable if $\Lambda_p^V<0$.
\end{corollary}

\begin{proof}
	The assertion follows directly from
	Theorem~\ref{th.nonlinear.pmoment}
	by taking $q=1$ and $\chi_{ij}=1$ for all $i\ne j$.
\end{proof}

\begin{remark}\label{rem.nonlinear.linear.reduction}
	The upper bound in Theorem~\ref{th.nonlinear.pmoment}
	becomes exact if the generator inequality for $V^r$
	and the switching and impulsive comparisons hold
	as equalities along the solution trajectories.
	In this case, the conditional moment comparisons
	are equalities, since condition (iii) of
	Assumption~\ref{ass.nonlinear-moment} ensures
	that the relative diffusion coefficient of $V^r$
	is bounded.
	Since $V^r(x,i)$ is uniformly comparable to $|x|^p$
	by condition (i) of
	Assumption~\ref{ass.nonlinear-moment}, we obtain
	\begin{equation*}
		\lim_{t\to\infty}
		\frac1t\log\mathbb E|x(t)|^p
		=\Lambda_p^V.
	\end{equation*}
	Otherwise, the comparison generally provides only
	an upper bound, and the stability condition remains
	sufficient rather than necessary.
\end{remark}

\begin{corollary}\label{cor.nonlinear.rho.zero}
	Let the conditions of
	Corollary~\ref{cor.nonlinear.mode.independent}
	hold with $0\in\mathcal D_p$.
	If
	\begin{equation}\label{eq.rho.zero.condition}
		\rho(\mathcal K_p(0))<1,
	\end{equation}
	then system \eqref{eq.system} is
	$p$th moment exponentially stable.
\end{corollary}

\begin{proof}
	Since $\Xi+A_p$ is an irreducible Metzler matrix
	and $D_p$ is a positive diagonal matrix,
	$\mathcal K_p(\gamma)$ is strictly positive
	for every $\gamma\in\mathcal D_p$.
	Moreover, $\rho(\mathcal K_p(\gamma))$ is strictly
	decreasing in $\gamma$ on $\mathcal D_p$.
	Since
	\begin{equation*}
		\rho(\mathcal K_p(0))
		<1=\rho(\mathcal K_p(\Lambda_p^V)),
	\end{equation*}
	we obtain $\Lambda_p^V<0$.
	The conclusion follows from
	Corollary~\ref{cor.nonlinear.mode.independent}.
\end{proof}

\section{Applications and numerical simulations}
\label{sec.simulations}

Inspired by \cite{ZLSXD2020,CH2021,WLTWL2007,BH2012}, we consider a stochastic Lorenz system with Markovian switching and random impulses
\begin{equation}\label{sys.Lorenz}
	\left\{\begin{array}{l} 
		\begin{aligned}
			\mathrm{d}X( t ) =& f( {X( t ),\alpha( t )} )\mathrm{d}t + \sum\limits_{j = 1}^{m}A_j( \alpha( t ) )X( t )\mathrm{d}B_j( t )  ,\quad  t\ne   \iota_k , \\
		\end{aligned}\\
		X(t)=w_{\alpha(\iota_k)}X(\iota_k^-),\quad  t=\iota_k,\  k\in {\mathbb{N}}_+,\\
		(X(0),\alpha(0))= (x_0,\alpha_0 )\in\mathbb{R}^3\times\mathbb{M},
	\end{array}\right.
\end{equation}
where $X=(x_1,x_2,x_3)^\mathrm T$, $A_j(i)\in\mathbb R^{3\times 3}$ for all $i\in\mathbb M$ and $j=1,\cdots,m$. Moreover, $f(X,i)=(\kappa_1(i)(x_2-x_1),
\kappa_2(i)x_1-x_2-x_1x_3, x_1x_2-\kappa_3(i)x_3)^\mathrm T$. It follows
from calculation that for all $x\in\mathbb R^{3}$,
\begin{equation*}
	\begin{aligned}
		X^\mathrm Tf(X,i)
		=-\kappa_1(i)x_1^2
		+(\kappa_1(i)+\kappa_2(i))x_1x_2-x_2^2-\kappa_3(i)x_3^2
		\leq\tilde f_i|X|^2,
	\end{aligned}	 
\end{equation*} 
where
\begin{equation*}%\label{eq.Lorenz.f.bound}
	\tilde f_i
	=
	\max\left\{
	-\kappa_1(i)
	+\frac{\varsigma_i(\kappa_1(i)+\kappa_2(i))}{2},
	\frac{\kappa_1(i)+\kappa_2(i)}
	{2\varsigma_i}-1,
	-\kappa_3(i)
	\right\}
\end{equation*}
and $\varsigma_i>0$, $i\in\mathbb M$. 
%In fact, the continuous drift dynamics of system \eqref{sys.Lorenz} take the following form
%\begin{equation}\label{eq.Lorenz-system-drift-dynamics}
%	\left\{\begin{array}{l}
%		\dot{x_1}(t)={\kappa _1(\alpha(t))}( x_2(t)- x_1(t)), \\
%		\dot{x_2}(t)={\kappa _2(\alpha(t))} x_1(t)-x_2(t)-x_1(t)x_3(t), \\
%		\dot{x_3}(t)=x_1(t)x_2(t)-{\kappa _3(\alpha(t))} x_3(t),
%	\end{array}\right.
%\end{equation}
%where ${\kappa _1(i)}$, ${\kappa _ 2(i)}$ and ${\kappa _ 3(i)}$ are real positive parameters denoting the Prandt number, the Rayleigh number, and a geometric factor, respectively. The state variables ${x_1}$, ${x _2}$ and ${x _3}$ represent measures of fluid velocity and the spatial temperature distribution in the fluid layer under gravity.

\begin{corollary}\label{cor.Lorenz.AS}
	Let Assumptions~\ref{A.1} and
	\ref{A.nonlinear.nonzero} hold, and assume that there exist nonnegative constants $q_i$ and $v_i$ such that
	\begin{equation}\label{eq.Lorenz.noise.upper-as}
		\sum_{j=1}^{m}|A_j(i)X|^2
		\leq q_i|X|^2\quad\text{and}\quad \sum_{j=1}^{m}
		|X^\mathrm TA_j(i)X|^2\geq v_i|X|^4
	\end{equation}
	for every $X\in\mathbb R^3$ and $i\in\mathbb M$. If
	\begin{equation}\label{eq.Lorenz.AS.condition}
		\sum_{i\in\mathbb M}\varpi_i\left(
		\tilde f_i+\frac{q_i}{2}-v_i+\frac1\lambda\log w_i\right)<0,
	\end{equation}
	then system \eqref{sys.Lorenz} is almost surely exponentially stable.
	More precisely,
	\begin{equation*}\label{eq.Lorenz.AS.rate}
		\begin{aligned}
			\limsup_{t\to\infty}\frac1t\log|X(t)|\leq
			\sum_{i\in\mathbb M}\varpi_i\left(\tilde f_i+\frac{q_i}{2}
			-v_i+\frac1\lambda\log w_i\right)<0
			\quad\mathrm{a.s.}
		\end{aligned}
	\end{equation*}
\end{corollary}
\begin{proof}
	Choose the Lyapunov function $V(X,i)=|X|^2$. By \eqref{eq.Lorenz.noise.upper-as},
	\begin{equation*}
	\begin{aligned}
		\mathcal LV(X,i) &=2X^\mathrm Tf(X,i)+\sum_{j=1}^m|A_j(i)X|^2\leq
		(2\tilde f_i+q_i)V(X,i),
	\end{aligned}	 
	\end{equation*} 
	and
	\begin{equation*}
	\begin{aligned}
		|V_X(X,i)g(X,i)|^2 =4\sum_{j=1}^m
		|X^\mathrm TA_j(i)X|^2 \geq4v_iV^2(X,i).
	\end{aligned}	 
	\end{equation*} 
	 The local Lipschitz condition and $\mathcal LV(X,i)
	 \leq(2\tilde f_i+q_i)|X|^2$ ensure the existence of a unique
	 global solution by the Lyapunov nonexplosion criterion.
	 The nonzero property follows from Assumption \ref{A.nonlinear.nonzero}
	 and $w_i\neq0$ for all $i\in\mathbb M$. At each impulsive instant,
	 $V(w_iX,i)=w_i^2V(X,i)$. Theorem \ref{th.nonlinear.AS}
	 therefore applies with $q=2$, $\gamma_i=2\tilde f_i+q_i$,
	 $\zeta_i=4v_i$, and $\beta_i=w_i^2$. Consequently,
	\begin{equation*}
	\begin{aligned}
		\limsup_{t\to\infty} \frac1t\log|X(t)| &\leq
		\frac12\left[ \sum_{i\in\mathbb M}
		\varpi_i (2\tilde f_i+q_i-2v_i) +\frac2\lambda
		\sum_{i\in\mathbb M} \varpi_i\log w_i \right]\\
		&= \sum_{i\in\mathbb M} \varpi_i \left(
\tilde f_i+\frac{q_i}{2} -v_i+\frac1\lambda\log w_i \right).
	\end{aligned}	 
	\end{equation*} 
	The assertion follows from \eqref{eq.Lorenz.AS.condition}.
\end{proof}

\begin{corollary}\label{cor.Lorenz.pmoment}
	Let Assumptions \ref{A.1}, \ref{A.nonlinear.local}, and
	\ref{A.nonlinear.nonzero} hold, and assume that there exist nonnegative constants $q_i$ and $v_i$ such that
	\begin{equation}\label{eq.Lorenz.noise.upper}
		\sum_{j=1}^{m}|A_j(i)X|^2
		\leq q_i|X|^2\quad\text{and}\quad \sum_{j=1}^{m}
		|X^\mathrm TA_j(i)X|^2
		\geq v_i|X|^4
	\end{equation}
	for every $X\in\mathbb R^3$ and $i\in\mathbb M$. For any $p>0$, define
	\begin{equation*}\label{eq.Lorenz.ap}
		\begin{aligned}
			a_i(p)& = p\tilde f_i+\frac p2q_i +\frac{p(p-2)^+}{2}q_i 
		 -\frac{p(2-p)^+}{2}v_i,
		\end{aligned}
	\end{equation*}
	where $u^+=\max\{u,0\}$. Set $ A_p=\operatorname{diag}
	(a_1(p),\cdots,a_M(p))$ and $D_p=\operatorname{diag} (|w_1|^p,\cdots,|w_M|^p)$. 
	Suppose that $F$ is nonarithmetic
	and that the matrix kernel
	\begin{equation}\label{eq.Lorenz.Kp}
		\mathcal K_p(\gamma) = \int_{(0,\infty)} \mathrm e^{-\gamma s}
		\mathrm e^{(\Xi+A_p)s} D_pF(\mathrm ds)
	\end{equation}
	is finite entrywise on an open
	interval $\mathcal D_p$ containing
	a point $\Lambda_p^V$ satisfying
	$\rho\bigl(
		\mathcal K_p(\Lambda_p^V)
		\bigr)=1$. 
	Then, for every $X_0\neq0$,
	\begin{equation*}\label{eq.Lorenz.p.rate}
		\limsup_{t\to\infty}
		\frac1t\log\mathbb E|X(t)|^p
		\leq\Lambda_p^V.
	\end{equation*}
	 In particular, system \eqref{sys.Lorenz} is $p$th moment exponentially stable provided that $\Lambda_p^V<0$.
\end{corollary}
\begin{proof}
	Choose the Lyapunov function
	$V(X,i)=|X|^2$.
	By \eqref{eq.Lorenz.noise.upper},
	\begin{equation*}
	\begin{aligned}
		\mathcal A_iV(X,i) =2X^{\mathrm T}f(X,i)
		+\sum_{j=1}^m|A_j(i)X|^2 \leq(2\tilde f_i+q_i)V(X,i).
	\end{aligned}	 
	\end{equation*} 
	Moreover,
	\begin{equation*}
	\begin{aligned}
		|V_X(X,i)g(X,i)|^2 =4\sum_{j=1}^m
		|X^{\mathrm T}A_j(i)X|^2 \geq4v_iV^2(X,i).
	\end{aligned}	 
	\end{equation*} 
	By the Cauchy--Schwarz inequality,
	\begin{equation*}
	\begin{aligned}
		|V_X(X,i)g(X,i)|^2 \leq
		4|X|^2\sum_{j=1}^m|A_j(i)X|^2 \leq4q_iV^2(X,i).
	\end{aligned}	 
	\end{equation*} 
	Since $V$ is mode-independent, $V(X,j)=V(X,i)$, $ i,j\in\mathbb M$. 
	Furthermore, at each impulsive instant,
\begin{equation*}
	V(w_iX,i)=|w_i|^2V(X,i). 
\end{equation*} 
	Thus conditions (i)--(v) of
	Theorem~\ref{th.nonlinear.pmoment}
	hold with $q=2$, $ a_i=2\tilde f_i+q_i$, $\zeta_i=4v_i$, $
		\bar\zeta_i=4q_i$, $\chi_{ij}=1$, and $
		\beta_i=|w_i|^2$. 
	Since $r=p/2$, the growth
	coefficient in
	Theorem~\ref{th.nonlinear.pmoment}
	becomes
	\begin{equation*}
	\begin{aligned}
		a_i(p)
		= p\tilde f_i+\frac p2q_i
		+\frac{p(p-2)^+}{2}q_i -\frac{p(2-p)^+}{2}v_i.
	\end{aligned}	 
	\end{equation*} 
	Moreover, $\tilde\Xi_p=\Xi$ and $D_p=\operatorname{diag}(|w_1|^p,|w_2|^p,\cdots,|w_M|^p)$. Consequently, the matrix kernel in Theorem~\ref{th.nonlinear.pmoment}
	coincides with \eqref{eq.Lorenz.Kp}. The assertions follow directly
	from that theorem.
\end{proof}

\begin{example}
We consider system \eqref{sys.Lorenz} with
the initial condition
$x_0=(1,1,1)^{\mathrm T}$ and $\alpha_0=1$.
The parameters are chosen as $\kappa_1(1)=14$, $ \kappa_1(2)=10$, $ \kappa_2(1)=25$, $ \kappa_2(2)=28$, $\kappa_3(1)=5/3$, $ \kappa_3(2)=8/3$. 
Let $\alpha(t)$ be a continuous-time
Markov chain on $\mathbb M=\{1,2\}$
with generator
\begin{equation*}
	\Xi=
	\begin{pmatrix}
		-4&4\\
		1&-1
	\end{pmatrix}.	 
\end{equation*} 
Its stationary distribution is $\varpi=(1/5,4/5)$.	 
\end{example} 
We first consider random impulses generated
by a Poisson process $N(t)$ with intensity $2$, independent of the Markov chain and Brownian motion. Thus the interarrival
times are exponentially distributed with mean $\lambda=1/2$, and
$F(\mathrm ds)=2\mathrm e^{-2s} \mathrm ds$. The impulsive coefficients are chosen as $w_1=0.8$ and $w_2=0.35$.

\medskip
\noindent
{\bf Case I: Dynamics without Brownian motion.}

\begin{figure}[htbp]
	\centering
	\begin{minipage}[b]{0.48\textwidth}
		\centering
		\includegraphics[height=4cm,width=\linewidth]{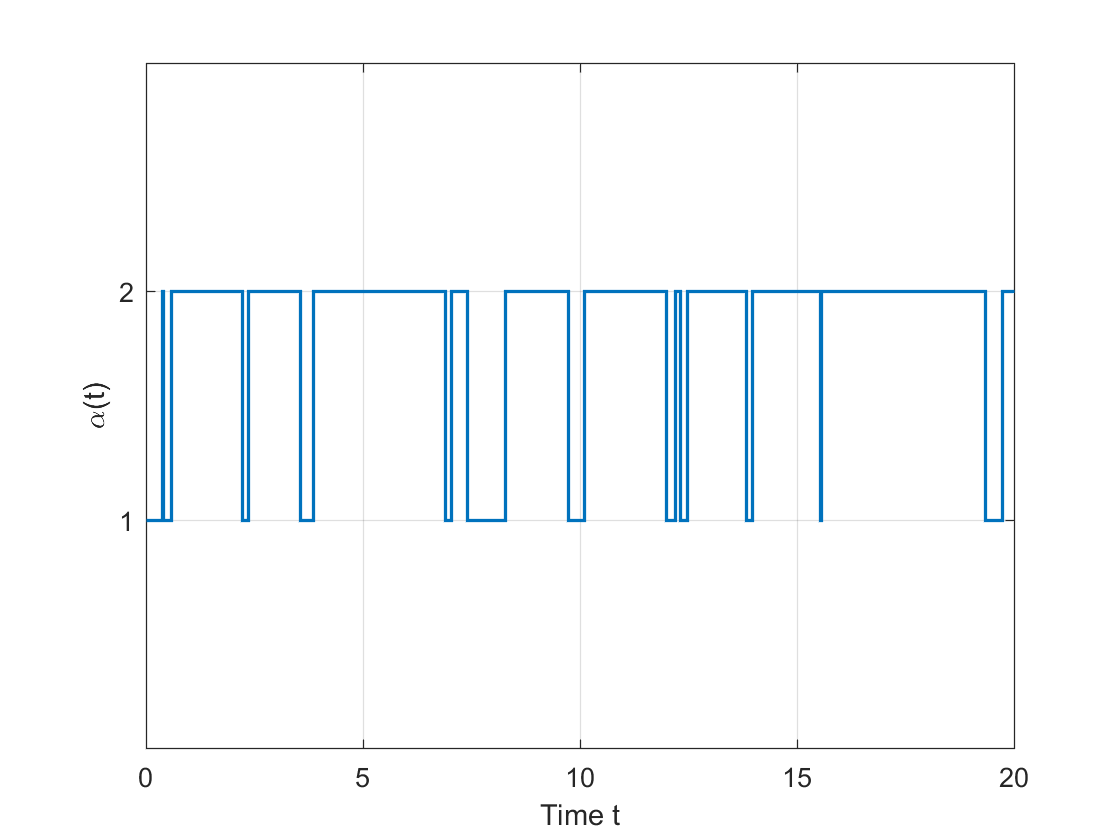}
		\caption{Sample path of the Markov chain
			$\alpha(t)$.}
		\label{fig1}
	\end{minipage}
	\hfill
	\begin{minipage}[b]{0.48\textwidth}
		\centering
		\includegraphics[height=4cm,width=\linewidth]{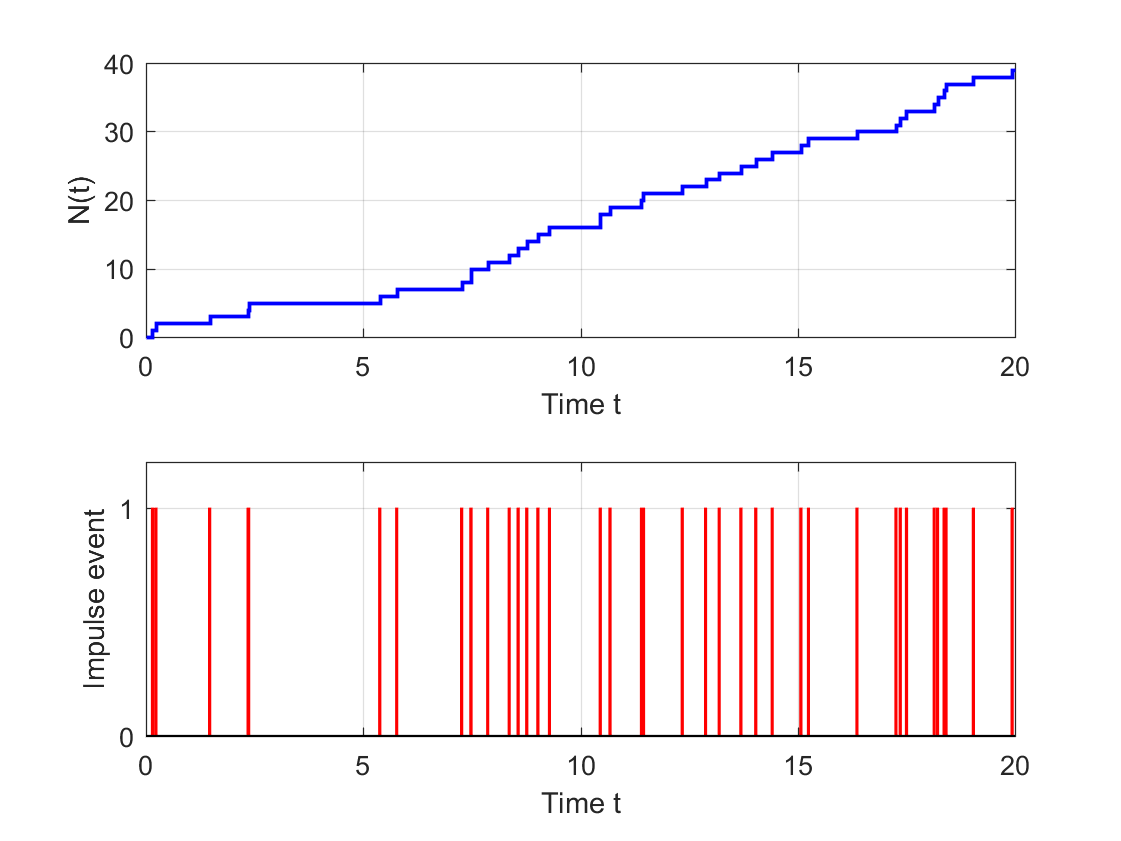}
		\caption{Poisson process and random impulsive instants.}
		\label{fig2}
	\end{minipage}
\end{figure}

\begin{figure}[htbp]
	\centering
	\begin{minipage}[b]{0.48\textwidth}
		\centering
		\includegraphics[height=4cm,width=\linewidth]{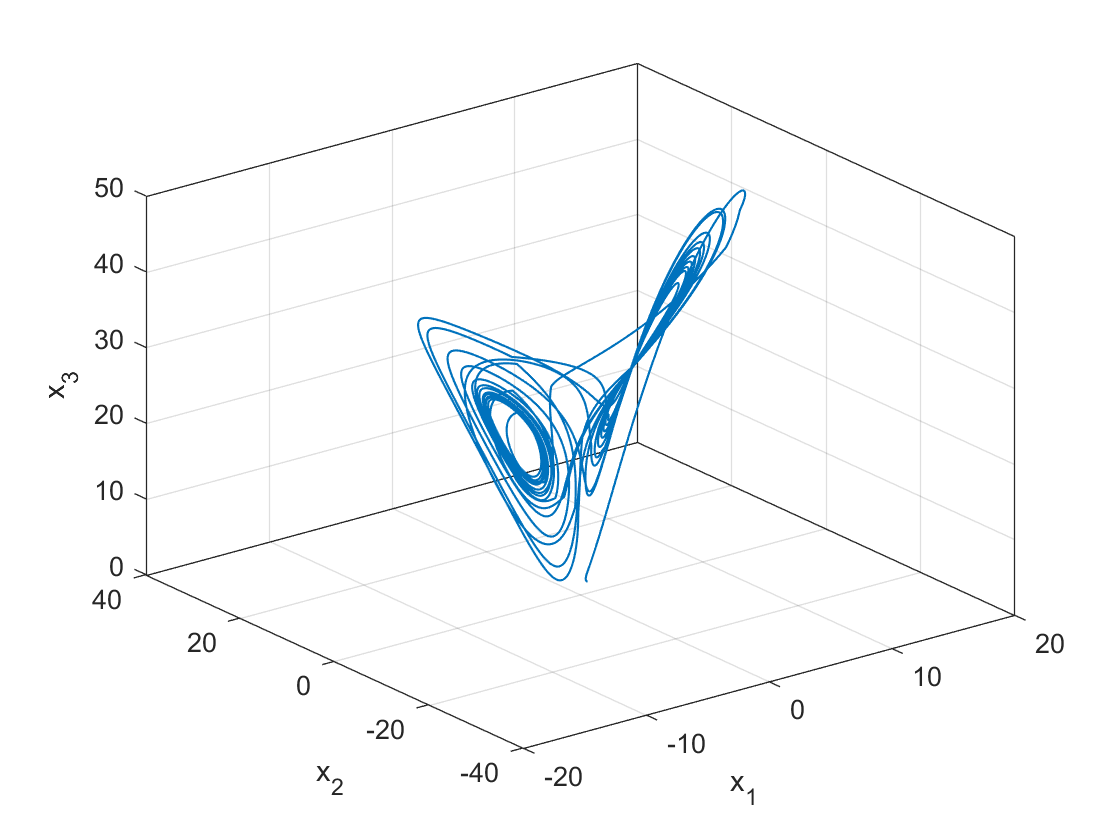}
		\caption{Phase portrait of system
			\eqref{sys.Lorenz} without Brownian motion.}
		\label{fig3}
	\end{minipage}
	\hfill
	\begin{minipage}[b]{0.48\textwidth}
		\centering
		\includegraphics[height=4cm,width=\linewidth]{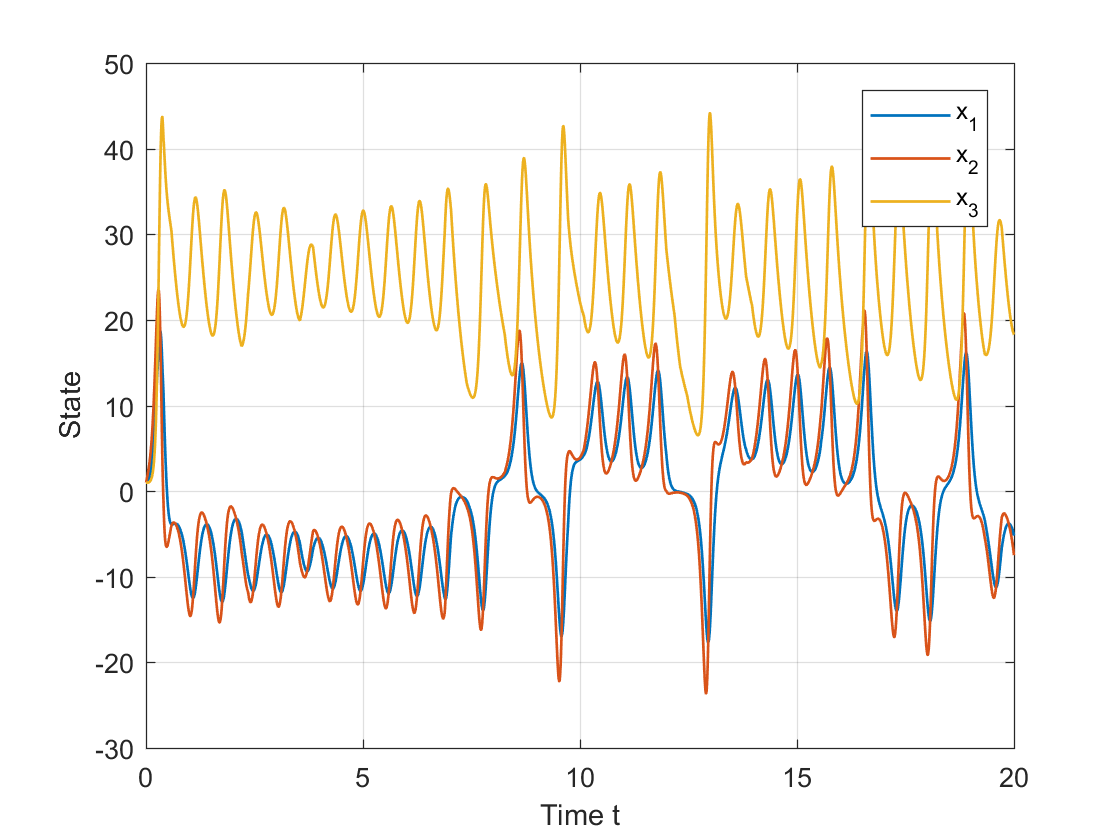}
		\caption{State trajectories of system
			\eqref{sys.Lorenz} without Brownian noise.}
		\label{fig4}
	\end{minipage}
\end{figure}

We first consider the case without Brownian motion by setting
$A_j(i)=0$ for all $i\in\mathbb M$ and $j=1,\cdots,m$, while keeping
the Markovian switching and random impulses unchanged.
Figs. \ref{fig1} and \ref{fig2} show a sample path of $\alpha(t)$
and the Poisson counting process with its impulsive instants,
respectively. The phase portrait and state
trajectories are plotted in Figs. \ref{fig3} and \ref{fig4}.
The trajectories exhibit complex nonlinear behavior without
converging to the origin over the simulated time interval.

For the case without Brownian motion,
substituting $\tilde f_1=13.105$, $\tilde f_2=14.079$, and
$\lambda=1/2$ into the upper bound for the sample Lyapunov exponent
gives
\begin{equation*}
\begin{aligned}
%	\Lambda_{\mathrm{AS}}^{(0)} =
	\sum_{i=1}^{2}\varpi_i \left( \tilde f_i+\frac1\lambda\log w_i
	\right) \approx 12.115>0.
\end{aligned}	 
\end{equation*} 
The sufficient condition for almost sure exponential stability is therefore not satisfied. For the $1/2$th moment stability criterion, the absence of Brownian noise gives $q_i=v_i=0$, and hence
%\begin{equation*}
$A_{1/2}^{(0)} =
\begin{pmatrix}
	6.553&0\\
	0&7.04
\end{pmatrix}$.	 
%\end{equation*} 
For the exponentially distributed interarrival times, the corresponding
spectral root is
\begin{equation*}
\begin{aligned}
	\Lambda_{1/2}^{V,(0)} = s\left( \Xi+A_{1/2}^{(0)}
	+2(D_{1/2}-\mathcal E_2)
	\right) \approx 6.247>0.
\end{aligned}	 
\end{equation*} 
Therefore, neither the almost sure nor the $1/2$th moment exponential
stability criterion guarantees stability in the absence of Brownian
motion. %These positive upper bounds, however, do not imply instability.

\medskip
\noindent
{\bf Case II: Stabilization by Brownian noise.}

We next introduce Brownian motion
with $m=1$ and $A_1(1)=5.2\mathcal E_3$ and $A_1(2)=8.6\mathcal E_3$. 
Consequently, $q_1=v_1=27.04$ and $q_2=v_2=73.96$. 
Choosing $\varsigma_1=1.39$ and
$\varsigma_2=1.26$, we obtain $\tilde f_1=13.105$ and $ \tilde f_2=14.079$. 

\medskip
\noindent
\emph{Almost sure exponential stability.}

Substituting the above parameters into
\eqref{eq.Lorenz.AS.condition}, we have
\begin{equation*}
\begin{aligned}
	%\Lambda_{\mathrm{AS}}^{(B)} &=
	\sum_{i=1}^{2}\varpi_i
	\left( \tilde f_i+\frac{q_i}{2}
	-v_i+\frac1\lambda\log w_i
	\right) \approx -20.173<0.
\end{aligned}	 
\end{equation*} 
Therefore, the sufficient condition
for almost sure exponential stability
is satisfied. More precisely,
\begin{equation*}
\limsup_{t\to\infty}\frac1t\log|X(t)|\leq -20.173\quad\mathrm{a.s.}	 
\end{equation*}
With the introduction of Brownian noise, the upper bound for the sample Lyapunov exponent decreases from approximately
$12.115$ to $-20.173$. This suggests that Brownian perturbations
can enhance the almost sure exponential stability of the system.

\medskip
\noindent
\emph{$p$th moment exponential stability.}

We now verify the criterion in Corollary \ref{cor.Lorenz.pmoment}
for $p=1/2$. Since $0<p<2$, the growth coefficients are given by
\begin{equation*}
a_i(p)=p\tilde f_i+\frac p2q_i-\frac{p(2-p)}2v_i.	 
\end{equation*} 
For $p=1/2$, we obtain $a_1(1/2)=3.1725$ and $ a_2(1/2)=-2.2055$. 
Hence,
%\begin{equation*}
$A_{1/2}=
\begin{pmatrix}
	3.173&0\\
	0&-2.206
\end{pmatrix} $ and  $
D_{1/2}=
\begin{pmatrix}
	{0.894}&0\\
	0&{0.592}
\end{pmatrix}$.	 
By Corollary \ref{cor.Lorenz.pmoment}, the matrix-renewal kernel is
\begin{equation*}\label{eq.example-pth.kernel}
	\mathcal K_{1/2}(\gamma) = \int_0^\infty 2\mathrm e^{-(\gamma+2)s}
	\mathrm e^{(\Xi+A_{1/2})s} D_{1/2} \mathrm ds.
\end{equation*}
Whenever $\gamma+2>s(\Xi+A_{1/2})$, the integral is finite and
\begin{equation*}
\mathcal K_{1/2}(\gamma) = 2\left[ (\gamma+2)\mathcal E_2 -(\Xi+A_{1/2})
\right]^{-1}D_{1/2}.	 
\end{equation*} 
The spectral equation $\rho\bigl(
\mathcal K_{1/2}(\Lambda_{1/2}^V)\bigr)=1$ 
is therefore equivalent to
$\Lambda_{1/2}^V = s\left( \Xi+A_{1/2} +2(D_{1/2}-\mathcal E_2) \right)$, 
where $s(\cdot)$ denotes the spectral abscissa. Direct calculation gives
\begin{equation*}
\begin{aligned}
	 \Xi+A_{1/2} +2(D_{1/2}-\mathcal E_2) \approx
	\begin{pmatrix}
		-1.039&4\\
		1&-4.022
	\end{pmatrix}.
\end{aligned}	 
\end{equation*} 
The eigenvalues are approximately
$-0.035$ and $-5.026$.
Consequently,
\begin{equation*}
\Lambda_{1/2}^V\approx-0.035<0.	 
\end{equation*} 
It follows from Corollary \ref{cor.Lorenz.pmoment}
that system \eqref{sys.Lorenz} is $1/2$th moment exponentially
stable. In particular,
\begin{equation*}
\limsup_{t\to\infty} \frac1t\log\mathbb E|X(t)|^{1/2} \leq-0.035<0.	 
\end{equation*} 

\begin{figure}[htbp]
	\centering
	\begin{minipage}[b]{0.48\textwidth}
		\centering
		\includegraphics[height=4cm,width=\linewidth]{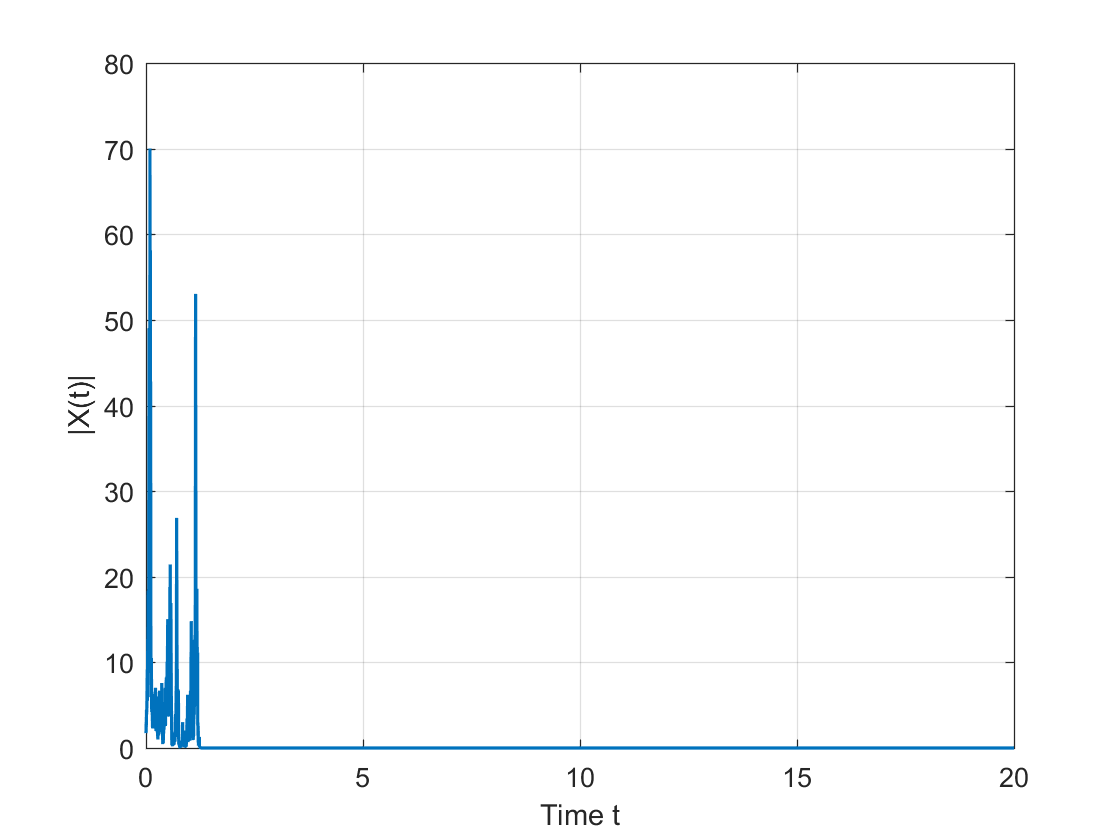}
		\caption{Sample trajectories of the state norm $|X(t)|$ under Brownian motion and random impulses.}
		\label{fig5}
	\end{minipage}
	\hfill
	\begin{minipage}[b]{0.48\textwidth}
		\centering
		\includegraphics[height=4cm,width=\linewidth]{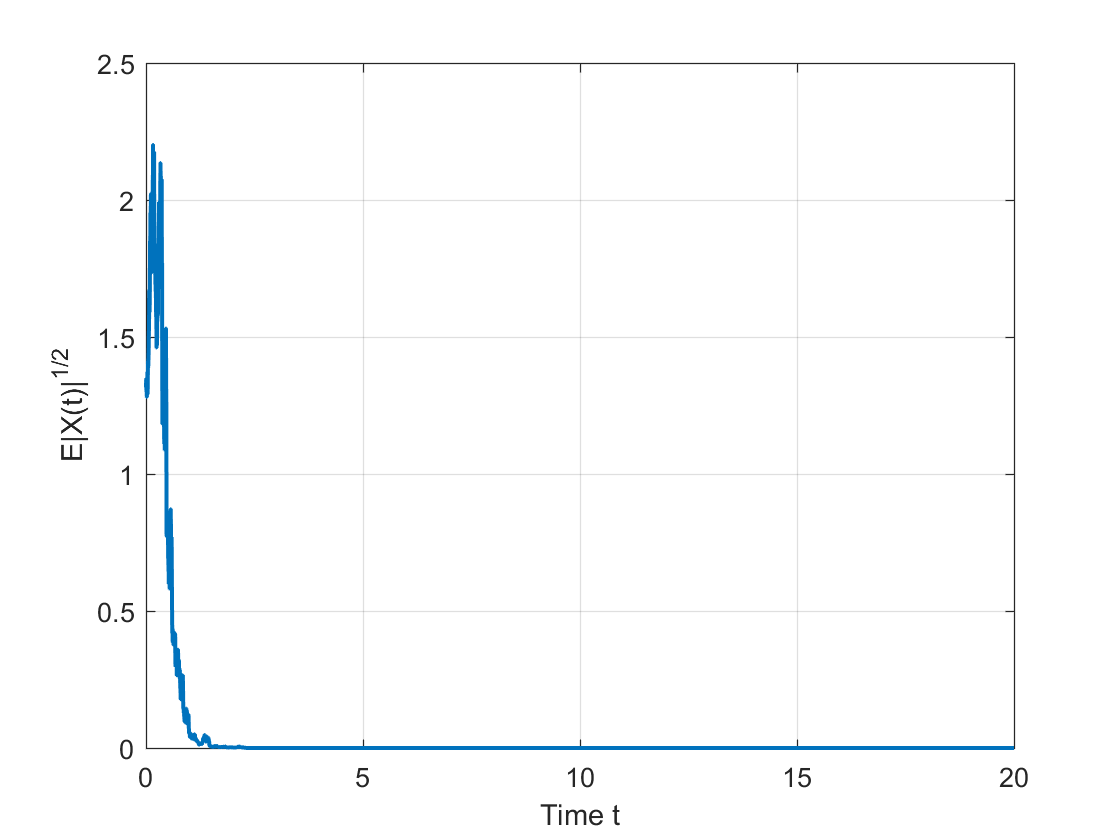}
		\caption{Numerical estimate of $\mathbb E|X(t)|^{1/2}$ under Brownian motion and random impulses.}
		\label{fig6}
	\end{minipage}
\end{figure}

Without Brownian noise, the growth matrix reduces to
$A_{1/2}^{(0)} =\operatorname{diag}({\tilde f_1}/{2}, {\tilde f_2}/{2})$. 
The corresponding spectral abscissa is positive, and the sufficient
condition for $1/2$th moment exponential stability is not satisfied.
The results for both almost sure and $1/2$th moment stability indicate
that Brownian perturbations may have a stabilizing effect.
Figs. \ref{fig5} and \ref{fig6} show the simulated state norms
and estimated $1/2$th moments, respectively.

\medskip
\noindent
{\bf Case III: Effects of the renewal distribution.}

We consider three Gamma interarrival distributions with shape parameters
$k=1,2,5$ and corresponding rate parameters $2k$. Their densities are
\begin{equation*}
	f_k(s)=\frac{(2k)^k}{\Gamma(k)}s^{k-1}\mathrm e^{-2ks},\quad s>0.
\end{equation*}
All three distributions have mean $\lambda=1/2$ and variance $1/(4k)$.
For $k=1$, the Gamma distribution reduces to the exponential distribution
used above.

For $p=1/2$, let $B_{1/2}=\Xi+A_{1/2}$. The corresponding matrix-renewal
kernel is
\begin{equation*}
	\begin{aligned}
		\mathcal K_{1/2}^{(k)}(\gamma)&=\int_0^\infty
		\mathrm e^{-\gamma s}\mathrm e^{B_{1/2}s}
		D_{1/2}f_k(s)\mathrm ds=(2k)^k\left[
		(\gamma+2k)\mathcal E_2-B_{1/2}\right]^{-k}D_{1/2},
	\end{aligned}
\end{equation*}
provided that $\gamma+2k>s(B_{1/2})$. For each $k$, the corresponding
moment growth-rate bound $\Lambda_{1/2}^{V,(k)}$
is determined by $\rho (\mathcal K_{1/2}^{(k)}
	(\Lambda_{1/2}^{V,(k)}))=1$. 

We consider three renewal distributions: $\mathrm{Exp}(2)$, $\mathrm{Gamma}(2,4)$, and $\mathrm{Gamma}(5,10)$, where the two parameters
of the Gamma distribution denote its shape and rate, respectively.
All three distributions have the same mean $\lambda=1/2$
but different variances. The corresponding moment growth-rate bounds are
listed in Table~\ref{tab.renewal.comparison}.

\begin{table}[htbp]
	\centering
	\caption{Moment growth-rate bounds for different
		renewal distributions.}
	\label{tab.renewal.comparison}
	\begin{tabular}{lcc}
		\toprule
		Distribution & Variance & $\Lambda_{1/2}^{V}$ \\
		\midrule
		$\mathrm{Exp}(2)$       & $0.25$ & $-0.035$ \\
		$\mathrm{Gamma}(2,4)$   & $0.125$ & $-0.056$ \\
		$\mathrm{Gamma}(5,10)$  & $0.05$ & $-0.07$ \\
		\bottomrule
	\end{tabular}
\end{table}

As shown in Table \ref{tab.renewal.comparison}, all three spectral roots are negative, but their values differ despite the common mean interarrival time. By contrast, the upper bound for the sample Lyapunov
exponent remains unchanged at $-20.173$. This illustrates the different dependence of the two stability bounds on the renewal distribution.

	\section{Conclusion}
	\label{sec.Conclusion}

	The stability analysis of regime-switching diffusions
	with renewal-driven impulses requires particular attention to the dependence induced by renewal sampling and the common switching process. In this paper, these dependencies have been addressed
	through large deviation and matrix-renewal methods. For linear scalar systems, the sample Lyapunov exponent is determined by stationary averages and depends on the renewal distribution only through its mean.
	Under suitable conditions, the moment Lyapunov exponent is characterized by a matrix-renewal spectral equation and generally depends on the entire renewal distribution. Despite this difference, the two exponents are connected through the low-order consistency relation $\lim_{p\to0}\Lambda_p/p=\Lambda$.
	The matrix-renewal approach also extends to nonlinear systems through Lyapunov comparison arguments. The stochastic Lorenz example illustrates the resulting stability criteria, the potential stabilizing effect of Brownian noise, and the influence of the renewal
	distribution on moment growth-rate bounds.

\end{document}